\documentclass[11pt,reqno,a4wide]{article}
\usepackage{a4wide}
\usepackage{eurosym}
\usepackage{comment}
\usepackage{mathptmx}
\usepackage{amssymb}
\usepackage{amsfonts}
\usepackage{amsthm}
\usepackage{amsmath}
\usepackage{graphicx}
\usepackage{caption}
\usepackage{shadow}
\usepackage[all]{xy}
\usepackage{enumerate}
\usepackage{makeidx}
\usepackage{mathrsfs}
\usepackage{upgreek}
\usepackage{stmaryrd}
\usepackage[utf8]{inputenc}
\usepackage{array}
\usepackage{tikz-cd}
\usepackage{thumbpdf}
\usepackage[pagebackref]{hyperref}
\usepackage{textcomp}
\usepackage{chapterbib}
\usepackage{graphics}
\usepackage{longtable}
\usepackage{bm}
\usepackage{adjustbox}
\usepackage{centernot}
\usepackage{setspace}
\usepackage{imakeidx}
\usepackage{tikz}
\usepackage{tikz-cd}
\usepackage{float}

\usetikzlibrary{positioning}
\makeindex
\newtheorem{theorem}{Theorem}[section]
\newtheorem{lem}[theorem]{Lemma}
\newtheorem{thm}[theorem]{Theorem}
\newtheorem{prop}[theorem]{Proposition}
\newtheorem{cor}[theorem]{Corollary}
\theoremstyle{definition}
\newtheorem*{Beweis}{Proof}

\newtheorem{defn}[theorem]{Definition}
\newtheorem{definition}[theorem]{Definition}

\newtheorem{rem}[theorem]{Remark}
\newtheorem{rems}[theorem]{Remarks}
\newtheorem{punto}[theorem]{}
\theoremstyle{remark}

\newtheorem{ex}[theorem]{Example}

\input{tcilatex}
\begin{document}

\title{{On the Exchange Principle for Semirings}\thanks{\textbf{Keywords:}
Semiring; Exchange Principle; Subtractive Ideal; (Strongly Irreducible) Ideal; Modular Lattice;
Maximality-Transferring} \thanks{
\textbf{2020 Mathematics Subject Classification:} 16Y60; 06B05}}
\author{Jawad Abuhlail \\
\text{abuhlail@kfupm.edu.sa; abuhlail@yahoo.de}\\
Department of Mathematics\\
Center for Intelligent Secure Systems\\
King Fahd University of Petroleum $\&$ Minerals\\
31261 Dhahran, KSA}
\date{\today }
\maketitle

\begin{abstract}
A given property $\mathbf{P}$ of ideals of a semiring $S$ is said to follow
the \emph{exchange principle} iff any subtractive ideal $I$ of $S$ has $%
\mathbf{P}$ in the class $\mathfrak{I}(S)$ of all ideals of $S$ if and only
if $I$ has $\mathbf{P}$ in the subclass $\mathfrak{K}(S)$ of subtractive
ideals. We prove that several properties, \emph{e.g.} primeness and
semiprimenss, follow this exchange principle over arbitrary demirings. On
the other hand, we provide counterexamples, even over commutative semirings,
to the \emph{wrong claims} that properties like being finitely generated,
maximality, irreducibility, strong irreducibility follow the exchange
principle. Moreover, we provide sufficient conditions that fix some of the
wrong results/proofs in the literature.
\end{abstract}

\section*{Introduction}

\bigskip

A semiring is \emph{roughly} a ring not necessarily with subtraction in the
sense that for a semiring $S,$ the datum $(S,+,0)\ $is a commutative monoid
which is \emph{not necessarily} a group. Semirings have some roots in works
of Galois and Dedekind; however, they were introduced \emph{formally} only
in 1934 by Vandiver \cite{Van1934}, as algebraic structures that \emph{%
naturally} unify rings and bounded distributive lattices.

\bigskip

Since they were introduced in 1958 by Henriksen \cite{Hen1958}, the
so-called \emph{subtractive ideals }$(k$\emph{-ideals})\ of semirings played
a fundamental role in filling, at least partially, the gap between the \emph{%
nice} Ideal Theory of Rings and the \emph{weird} Ideal Theory of Semirings.
However, the slippery nature of semiring and subtractive ideals resulted in
many mistakes in the literature! We highlighted some of these mistakes in
our recent manuscripts (\cite{Abu2026}, \cite{Abu2026-B}) and fixed most of
the related results. We continue the work we began in these two manuscripts,
provide counterexamples to some wrong claims in \cite{GD2024}, and fix
whatever fixable (including a wrong proof of a correct statement).

\bigskip

We follow \cite{GD2024} in investigating the so called \textbf{exchange
principle, }which plays a key role in studying distinguished classes of $k$%
-ideals of semirings. Let $\mathbf{P}$ be the defining property of some
class $X$ of ideals of a semiring. The exchange principle can be stated as%
\begin{equation*}
\text{ subtractive ideal }+\text{ }\mathbf{P\ }\text{ideal }=k\text{-}%
\mathbf{P}\text{ ideal (i.e. }\mathfrak{K}(S)\cap \mathfrak{I}^{\mathbf{P}%
}(S)=\mathfrak{K}^{\mathbf{P}}(S)\text{),}
\end{equation*}%
where $\mathfrak{K}^{\mathbf{P}}(S)$ is the class of subtractive ideals
satisfying the \emph{restricted }$k$\emph{-version} of $\mathbf{P}$ using
\emph{only} subtractive ideals in $\mathfrak{K}(S)$, and $\mathfrak{I}^{%
\mathbf{P}}(S)\ $is the class of ideals satisfying the \emph{original }%
definition of $\mathbf{P}$ in the class $\mathfrak{I}(S)$ of \emph{all}
ideals of $S.$ In other words, a property $\mathbf{P}$ follows the \emph{%
exchange principle} iff any \emph{subtractive} ideal that passes the
defining test in $\mathfrak{K}(S)$ is guaranteed to pass it in $\mathfrak{I}%
(S)$ and vice versa (the reverse direction is \emph{usually} automatic).

\bigskip

It was claimed in \cite{GD2024} that three properties of ideals of
commutative semirings follow the exchange principle: $\mathbf{M}$ of being
maximal, $\mathbf{I}$ of being \emph{irreducible,} and $\mathbf{SI}$ of
being \emph{strong irreducible. }Unfortunately, \textbf{none of them do} and
we provide counterexamples to each of these false claims. Moreover, we
provide sufficient conditions for each of them to hold over arbitrary, not
necessarily commutative,\ \emph{demirings} (which are roughly semirings not
necessarily unital, and no necessarily with an absorbing $0$).

\bigskip

The paper is organized as follows. In Section 1, we collect the needed basic
definitions and preliminaries from the Theory of Lattices and Theory of
Semirings. We make the convention that any lattice or demiring we begin with
has at least two elements (to avoid trivial cases).

\bigskip

In Section 2, we investigate the notions of \emph{prime}, $k$\emph{-prime},
\emph{semiprime} and $k$\emph{-semiprime} ideals of demirings and their
relation with maximal and $k$-maximal ideals. In Theorem \ref{lu-max-prime},
we show that every maximal ($k$-maximal) ideal of a demiring \emph{with
local units} is prime ($k$-prime). Theorem \ref{k-prime-prime} shows that
the property $\mathbf{Pr}$ of being prime follows the exchange principle,
and Theorem \ref{sem-exchange} shows that the property $\mathbf{SP}$ of
being semiprime follows the exchange principle.

\bigskip

Section 3 is devoted to several properties that \emph{fail} to follows the
exchange principle (e.g. $\mathbf{FG}$ of being finitely generated, $\mathbf{%
M}$ of being maximal, $\mathbf{I}$ of being irreducible and $\mathbf{SI}$ of
being strongly irreducible). Example \ref{3failures} shows that a $k$%
-finitely generated subtractive ideal need \emph{not} be finitely generated
(as an ordinary ideal). A demiring $S$ is said to be local ($k$-local) iff
it has a largest (subtractive)\ proper ideal that contains all proper
(subtractive) ideals of $S.$ Example \ref{corrected-local} shows that
hemiring with a unique maximal ($k$-maximal) ideal is not necessarily local (%
$k$-local). A counterexample to \cite[Proposition 3.2]{GD2024} is Example %
\ref{B(3,2)}\ which shows that the subtractive ideal $\{0\}$ of what we call
the \emph{Alarc\'{o}n-Anderson basic semiring} $B(3,2)$ is $k$\emph{-maximal}
but \emph{not} maximal (an additional counterexample is \ref{C4}). While
Example \ref{kmax-not-max} is not new, it revisits and fixes a typo in \cite%
{SA1993} where it was shown that no $k$-maximal ideal of the semiring $%
\mathbb{W}_{+}^{\times }$ of whole numbers with the usual addition and
multiplication is maximal. In Proposition \ref{closure-not-S}, we fix \cite[%
Proposition 3.2]{GD2024} by introducing sufficient conditions for a demiring
$S$ to maximality-transferring, i.e. to guarantee that every $k$-maximal
ideal is maximal.

\bigskip

In Section 4, we investigate the possible transfer of the properties $%
\mathbf{I}$ (irreducible) and $\mathbf{SI}$ (strongly irreducible) for
subtractive ideals form $\mathfrak{K}(S)$ to $\mathfrak{I}(S).$ Example \ref%
{ex:N5} shows that these two properties do \emph{not} follows the exchange
principle in general, whence a counterexample to \cite[Proposition 3.16]%
{GD2024}. While Proposition 3.22 of \cite{GD2024} is correct, its proof in
\emph{invalid} as it relies on the wrong claims of Propositions 3.2 and 3.16
in the same paper. We fix the proof and provide the result in a much more
general form in Theorem \ref{main-SI}. Then we realize \cite{GD2024} for
(not necessarily commutative)\ unital demirings in Corollary \ref%
{main-unital}.

\bigskip

\section{Preliminaries}

\bigskip

In this section, we collect some basis definitions and result from the
Theory of Semirings and Semimodules (following \cite{Gol1999}) and Lattice
Theory (following \cite{Gra2010}). To avoid trivial cases, we follow the
convention that any lattice or demiring/hemiring/semiring \emph{we start with%
} \textbf{has at least two elements} (that does not apply to
two-sided/one-sided ideals). Moreover, we denote with%
\begin{equation*}
\mathbb{W}=\{0,1,2,3,\cdots \}\text{ (resp. }\mathbb{N}=\{1,2,3,\cdots \}%
\text{)}
\end{equation*}%
the poset of whole numbers (resp. natural numbers)\ with the usual order.

\bigskip

\subsection*{Semirings}

\bigskip

There is no unified definition of a \emph{semiring} in the literature. The
definitions vary from extremely general in which even the addition is \emph{%
not necessarily} commutative (e.g. \cite{GR1977}) to extremely restrictive
where both the addition and the multiplication are assumed to be commutative
in addition to assuming the existence of $1$ and absorbing $0$ (e.g. \cite%
{AA2008}). To avoid confusion, and since different definitions yield
different results (in general), we give the \emph{main types} of this family
of algebraic structures different names. Moreover, we try our best to prove
positive results for the most possible general version (\emph{demiring}),
and disprove wrong claims in the most possible restrictive version (\emph{%
commutative semiring}).

\bigskip

\begin{punto}
A \textbf{demiring} is a datum $S=(S,+,\cdot ),$ where $(S,+)$ is an Abelian
semigroup, $(S,\cdot )\ $is a semigroup and the multiplication distributes
over the addition from either side. A demiring $S$ is said to be \textbf{%
commutative} iff the semigroup $(S,\cdot )$ is commutative, and \textbf{%
unital} iff $(S,\cdot ,1)$ is a monoid.
\end{punto}

\bigskip

We make the convention that every demiring \emph{we begin with} has at least
two elements. This does not apply to two-sided (resp. left, right)\ ideals
each of which has at least one element.

\bigskip

\begin{punto}
Let $S=(S,+,\cdot )$ be a demiring. A two-sided (resp. left, right) ideals
of $S$ is a \emph{non-empty} subset $I\subseteq S$ such that $I+I\subseteq I$
and $SI\subseteq I$ and $IS\subseteq I$ (resp. $SI\subseteq I,$ $IS\subseteq
I).$ With an ideal of $S$, we mean a two-sided ideal. With $\mathfrak{I}(S)$
resp. (resp. $\mathfrak{I}_{l}(S),$ $\mathfrak{I}_{r}(S)$), we denote the
class of two-sided (resp. left, right)\ ideals of $S.$
\end{punto}

\begin{rems}
Let $(S,+,\cdot )$ be a demiring.

\begin{enumerate}
\item The two-sided (resp. left, right) ideal generated by a \emph{nonempty}
subset $A\subseteq S$ is the \emph{smallest} two-sided (resp. left, right)\
ideal of $S$ that contains $A.$

\item If $A,B$ are two-sided (resp. left, right)\ ideals of $S,$ then%
\begin{eqnarray*}
A+_{set}B &:&=\{a+b\text{ }\mid \text{ }a\in A,b\in B\};\text{ } \\
A+B &:&=(A\cup B)\cup (A+_{\text{set}}B); \\
A B &:&=\left\{ \sum_{(x,y)\in F}xy\text{ }\mid \text{ }\varnothing \neq F%
\underset{\text{finite}}{\subseteq }A\times B\right\} .
\end{eqnarray*}
\end{enumerate}
\end{rems}

\begin{punto}
A \textbf{pre-hemiring} is a demiring in which $(S,+,0)$ is a monoid. A
\textbf{hemiring }(resp. \textbf{left hemiring}, \textbf{right hemiring}) is
a pre-hemiring in which $\{0\}$ is a two-sided (resp. a right, left) ideal.
A \textbf{semiring} is a hemiring in which $(S,\cdot ,1)\ $is a monoid.
\end{punto}

\bigskip

\begin{punto}
Let $S=(S,+,\cdot )$ be a demiring. For any $A\subseteq S,$ we define%
\begin{equation*}
\overline{A}:=\{s\in S\text{ }\mid \text{ }s+a=\widetilde{a}\text{ for some }%
a,\widetilde{a}\in A\}.
\end{equation*}%
We call a non-empty subset $A\subseteq S$ \textbf{subtractive} iff $%
\overline{A}\subseteq A.$ If $A$ is closed under addition, then $A$ is
subtractive if and only if $A=\overline{A}.$ With $\mathfrak{K}(S)$ (resp. $%
\mathfrak{K}_{l}(S),$ $\mathfrak{K}_{r}(S)$), we denote the class of
subtractive two-sided (resp. left, right)\ ideals. We say that $S$ is
\textbf{bi-subtractive }(resp. \textbf{left subtractive}, \textbf{right
subtractive}) iff $\mathfrak{I}(S)=\mathfrak{K}(S)$ resp. (resp. $\mathfrak{I%
}_{l}(S)=\mathfrak{K}_{l}(S),$ $\mathfrak{I}_{r}(S)=\mathfrak{K}_{r}(S)$).
We call $S$ \textbf{subtractive }iff $S$ is left subtractive and right
subtractive.
\end{punto}

\begin{prop}
\label{modular-sem}\emph{(\cite[Proposition 2.4, Theorem 2.27]{Abu2026}) }%
Let $(L,\vee ,0)$ be a bounded join-semilattice with join-irreducible top $%
1\neq 0.$

\begin{enumerate}
\item $S_{\vee }(L):=(L;\vee ,0;\cdot _{\vee },1)$ is a semiring, where%
\begin{equation}
x+y:=x\vee y,\quad \text{ }x\cdot _{\vee }y:=%
\begin{cases}
x, & y=1, \\
y, & x=1, \\
0, & x\neq 1\neq y.%
\end{cases}
\label{mult-sem}
\end{equation}

\item The collection of \emph{all} ideals of $S_{\vee }(L)$ is%
\begin{equation}
\mathfrak{I}(S_{\vee }(L))=\{L\}\cup \{I\subseteq L\backslash \{1\}\text{ }|%
\text{ }0\in I\text{ and }I\text{ closed under }\vee \}.  \label{I(S0(L))}
\end{equation}

\item The subtractive closure of an ideal $I$ of $S_{\vee }(L)$ is%
\begin{equation*}
\overline{I}=\{x\in L\text{ }|\text{ }x\leq h\text{ for some }h\in
I\}=\bigcup_{h\in I}(\downarrow h].
\end{equation*}

\item $\mathfrak{K}(S_{\vee }(L))\cong \func{Idl}(L),$ where $\func{Idl}(L)$
is the lattice of \emph{order ideals}%
\begin{eqnarray*}
\func{Idl}(L) &=&\{\varnothing \neq J\subseteq \text{ }L\text{ }\mid \text{ }%
a\vee b\in J\Longleftrightarrow a,b\in J\} \\
&=&\{D\subseteq L\mid 0\in D,\text{ }D\text{ is down-set closed under}\vee \}
\end{eqnarray*}

\item $\mathfrak{K}(S_{\vee }(L))$ is a modular (distributive)\ lattice if
and only if $L$ is a modular (distributive)\ semilattice.$\blacksquare $
\end{enumerate}
\end{prop}

\subsection*{Lattices}

\bigskip

\begin{definition}
A partially ordered set $P$ with greatest element $1$ is called \textbf{%
coatomic} if every $x<1$ lies below a coatom. A coatom is a maximal element
\emph{strictly} below $1$.
\end{definition}

\begin{punto}
In both diagrams below, the underlying set is $\{e,a,b,c,t\},$ where $e$ is
the bottom and $t$ is the top.
\begin{figure}[th]
\centering
\begin{minipage}{0.47\textwidth}
\centering
\begin{tikzpicture}[scale=1.0, every node/.style={circle,draw,fill=white,inner sep=1.5pt,minimum size=7mm}]
  \node (e) at (0,0) {$e$};
  \node (a) at (-1.15,1) {$a$};
  \node (c) at (-1.15,2) {$c$};
  \node (t) at (0,3) {$t$};
  \node (b) at (1.15,1.5) {$b$};
  \draw (e)--(a)--(c)--(t);
  \draw (e)--(b)--(t);
\end{tikzpicture}
\label{pentagon}
\caption{The \textbf{pentagon} lattice $N_5$.}
\end{minipage}
\hfill
\begin{minipage}{0.47\textwidth}
\centering
\begin{tikzpicture}[scale=1.0, every node/.style={circle,draw,fill=white,inner sep=1.5pt,minimum size=7mm}]
  \node (e) at (0,0) {$e$};
  \node (a) at (-1.15,1.35) {$a$};
  \node (b) at (0,1.65) {$b$};
  \node (c) at (1.15,1.35) {$c$};
  \node (t) at (0,3) {$t$};
  \draw (e)--(a);
  \draw (e)--(b);
  \draw (e)--(c);
  \draw (a)--(t);
  \draw (b)--(t);
  \draw (c)--(t);
\end{tikzpicture}
\label{diamond}
\caption{The \textbf{diamond} lattice $M_3$.}
\end{minipage}
\label{pent-diamond}
\end{figure}
The covering relations are
\begin{eqnarray*}
N_{5} &:&e\prec a\prec c\prec t;\qquad e\prec b\prec t;\qquad b\parallel a,c;
\\
M_{3} &:&e\prec a,b,c;\qquad a,b,c\prec t;\qquad a\parallel b\parallel c.
\end{eqnarray*}
\end{punto}

\begin{punto}
We say that a lattice $(L,\wedge ,\vee )\ $is

\textbf{bounded }iff there are $0,1\in L$ such that $0\leq x\leq 1$ for all $%
x\in L;$

\textbf{complete} iff $\bigwedge\limits_{x\in A}x\in L$ and $%
\bigvee\limits_{x\in A}x\in L$ for \emph{any} (possibly infinite, or empty)
subset $A\subseteq L;$

\textbf{modular} iff for all $x,y,z\in L$ with $x\leq z,$ we have%
\begin{equation*}
(x\vee y)\wedge z=x\vee (y\wedge z);
\end{equation*}

\textbf{distributive} iff $x,y,z\in L$ we have%
\begin{eqnarray*}
(x\vee y)\wedge z &=&(x\wedge z)\vee (y\wedge z) \\
\text{(equivalently, }(x\wedge y)\vee z &=&(x\vee z)\wedge (y\vee z)\text{).}
\end{eqnarray*}
\end{punto}

\begin{lem}
\label{mod-dist}Let $(L,\wedge ,\vee )$ be \emph{any} lattice.

\begin{enumerate}
\item $L$ is modular if and only if $L$ contains \emph{no} sublattice
isomorphic to the pentagon $N_{5}$.

\item $L$ is distributive if and only if $L$ contains \emph{no} sublattice
isomorphic to $N_{5}$ or to the diamond $M_{3}$.
\end{enumerate}
\end{lem}

\bigskip

\section{The Exchange Principle}

\bigskip

The so called \textbf{exchange principle }plays a key role in studying
distinguished classes of $k$-ideals of semirings. Let $\mathbf{P}$ be the
defining property of ideals of semiring. The exchange principle can be
stated as%
\begin{equation*}
\text{ subtractive ideal }+\text{ }\mathbf{P\ }\text{ideal }=k\text{-}%
\mathbf{P}\text{ ideal (i.e. }\mathfrak{K}(S)\cap \mathfrak{I}^{\mathbf{P}%
}(S)=\mathfrak{K}^{\mathbf{P}}(S)\text{),}
\end{equation*}%
where $\mathfrak{K}^{\mathbf{P}}(S)$ is the class of \emph{subtractive}
ideals satisfying the \emph{restricted }$k$\emph{-version} of the property $%
\mathbf{P}$ and $\mathfrak{I}^{\mathbf{P}}(S)\ $is the class of all ideals
of $S$ satisfying the \emph{original} definition of the property $\mathbf{P}$%
.

\bigskip

\subsection*{Primeness}

\bigskip

We revisit the notions of prime ideals and $k$-prime ideals of a (not
necessarily unital) demiring. We prove that the primality property $\mathbf{%
Pr}$ of being a \emph{prime} ideal follows the exchange principle, i.e. $%
\mathrm{Spec}_{k}(S)=\mathfrak{K}(S)\cap \mathrm{Spec}(S),$ where $\func{Spec%
}_{k}(S)$ is the $k$-spectrum of $S,$ i.e. the class of $k$-prime ideals,
and $\mathrm{Spec}(S)$ is the class of all prime ideals of $S.$

\bigskip

\begin{punto}
Let $(S,+,\cdot )$ be a demiring. We call a \emph{proper }ideal $%
P\varsubsetneqq S:$

\textbf{prime} iff whenever $IJ\subseteq P$ for $I,J\in \mathfrak{I}(S)$ it
follows that $I\subseteq P$ or $J\subseteq P;$

$k$\textbf{-prime }iff $P$ is subtractive and whenever $IJ\subseteq P$ for
any $I,J\in \mathfrak{K}(S)$ it follows that $I\subseteq P$ or $J\subseteq
P; $

\textbf{completely prime} iff whenever $ab\in P$ for some $a,b\in S$ it
follows that $a\in P$ or $b\in P.$
\end{punto}

\begin{lem}
\label{prime-equiv}Let $(S,+,\cdot )$ be a demiring. The following are
equivalent for any \emph{proper} ideal $P$ of $S:$

\begin{enumerate}
\item $P$ is prime;

\item We have%
\begin{equation}
aSb\subseteq P\quad \Longrightarrow \quad a\in P\ \text{or}\ b\in P\qquad (%
\text{for all }a,b\in S).  \label{aSb}
\end{equation}
\end{enumerate}
\end{lem}

\begin{Beweis}
$(1\Longrightarrow 2)$ Let $P$ be a prime ideal. Let $a,b\in S$ satisfy $%
aSb\subseteq P.$ Suppose $a\notin P$ and $b\notin P.$ We construct three
auxiliary two-sided ideals. Consider the ideal%
\begin{equation*}
I:=\{x\in S\text{ }\mid \text{ }xSb\subseteq P\}\text{ and }
\end{equation*}%
and notice that $a\in I\backslash P$ and let $J$ be the ideal generated by $%
Sb:=\{sb$ $\mid $ $s\in S\},$ i.e.
\begin{equation*}
J:=\left\{ \sum_{k=1}^{n}z_{k}\text{ }\mid \text{ }n\geq 1,\ z_{k}\in Sb\cup
SbS\right\} ,\quad SbS:=\{sbt\text{ }\mid \text{ }s,t\in S\}.
\end{equation*}

\textbf{Claim:\ }$IJ\subseteq P.$ Let $x\in I,$ $y\in J$ and write%
\begin{equation*}
y=\sum_{k=1}^{n}z_{k},\qquad n\geq 1,\quad z_{k}\in Sb\cup SbS.
\end{equation*}%
For each $k$, we distinguish two cases.

\begin{itemize}
\item $z_{k}=s_{k}b$ for some $s_{k}\in S.$ In this case, $xz_{k}=xs_{k}b\in
P$ because $x\in I$.

\item $z_{k}=s_{k}bt_{k}$ for some $s_{k},t_{k}\in S.$ In this case, $%
xs_{k}b\in P$ and so%
\begin{equation*}
xz_{k}=xs_{k}bt_{k}=(xs_{k}b)t_{k}\in P.
\end{equation*}%
Consequently, $xz_{k}\in P$ in both cases. By distributivity, we have%
\begin{equation*}
xy=x\left( \sum_{k=1}^{n}z_{k}\right) =\sum_{k=1}^{n}xz_{k}\in P.
\end{equation*}%
Since every product of an element of $I$ with an element of $J$ belongs to $%
P,$ and $P$ is additively closed, we conclude that $IJ\subseteq P.$ Since $P$
is assumed to be a prime ideal, and since $I\nsubseteq P$ (recall that $a\in
I\backslash P$), we conclude that $J\subseteq P.$ Since $Sb\subseteq J$, we
conclude that $Sb\subseteq P.$ If $S$ is unital, then $b\in P$ and we are
done. Otherwise, consider the ideal%
\begin{equation*}
K:=\{x\in S\text{ }\mid \text{ }sx\in P\text{ for every }s\in S\}
\end{equation*}%
(notice that $b\in K;$ in particular, $K$ is nonempty). By the definition of
$K$, we have $SK\subseteq P.$ The set $S$ itself is a nonempty two-sided
ideal of $S$. Therefore, $S\subseteq P$ or $K\subseteq P.$ Since $P$ is
proper, we have $S\nsubseteqq P,$ whence $K\subseteq P.$ In particular, $%
b\in P,$ a contradiction. So, either $a\in P$ or $b\in P.$
\end{itemize}

$(\Longleftarrow )$ Assume (\ref{aSb}). \textbf{Claim:} $P$ is a prime ideal.

Let $I,J$ be arbitrary nonempty ideals of $S$ such that $IJ\subseteq P.$
Suppose that $I\nsubseteqq P$ and $J\nsubseteqq P.$ Choose $a\in I\backslash
P$ and $b\in J\backslash P.$ It follows that $aSb=(aS)b\subseteq IJ\subseteq
P,$ whence $a\in P$ or $b\in P$ contrary to our choices of $a$ and $b.$
Therefore, $I\subseteq P$ or $J\subseteq P.$ So, $P$ is a prime ideal.$%
\blacksquare $
\end{Beweis}

\begin{rem}
The ideal $K$ in the proof above allowed us to pass from $Sb\subseteq P$ to $%
b\in P$ without assuming the existence of a multiplicative identity. If $S$
were unital, then there is no need for this step.
\end{rem}

\begin{prop}
\label{cp-prime}Let $(S,+,\cdot )$ be a \emph{commutative} demiring. A
proper ideal $P$ is prime if and only if $P$ is completely prime.
\end{prop}

\begin{Beweis}
$(\Longrightarrow )$ Assume that $P$ is a prime ideal. Suppose that $ab\in
P. $ Since $S$ is commutative, the ideal $I(a)$ generated by $a$ and the
ideal $I(b)$ generated by $b$ are%
\begin{eqnarray*}
I(a) &=&\left\{ \sum_{i=1}^{m}u_{i}\text{ }\mid \text{ }m\geq 1,\ u_{i}\in
\{a\}\cup Sa\right\} ,\qquad \\
I(b) &=&\left\{ \sum_{j=1}^{n}v_{j}\text{ }\mid \text{ }n\geq 1,\ v_{j}\in
\{b\}\cup Sb\right\} .
\end{eqnarray*}%
\textbf{Claim:}\ $I(a)I(b)\subseteq P.$ Let
\begin{equation*}
x=\sum_{i=1}^{m}u_{i}\in I(a),\qquad y=\sum_{j=1}^{n}v_{j}\in I(b),
\end{equation*}%
where $u_{i}\in \{a\}\cup Sa$ and $v_{j}\in \{b\}\cup Sb.$ For every pair $%
(i,j)$, there are four possibilities (where $s,t\in S$ and $ab\in P$):%
\begin{equation*}
\begin{array}{c|ccc}
u_{i} & v_{j} & u_{i}v_{j} & u_{i}v_{j}\in P \\ \hline
a & b & ab & \checkmark \\
a & tb & t(ab) & \checkmark \\
sa & b & s(ab) & \checkmark \\
sa & tb & (st)(ab) & \checkmark%
\end{array}%
\qquad
\end{equation*}%
Therefore distributivity gives $xy=\sum_{i=1}^{m}\sum_{j=1}^{n}u_{i}v_{j}\in
P.$ It follows that $I(a)I(b)\subseteq P.$ Since $P$ is a prime ideal, it
follows that \emph{either} $I(a)\subseteq P$ whence $a\in P$ \emph{or }$%
I(b)\subseteq P$ whence $b\in P.$

$(\Longleftarrow )$ Assume that $P$ is a completely prime ideal. Let $A,B\in
\mathfrak{I}(S)$ satisfy $AB\subseteq P.$ Suppose $A\nsubseteqq P$ and pick
some $a\in A\backslash P.$ For every $b\in B$, we have $ab\in AB\subseteq P$%
. Since $P$ is completely prime and $a\notin P,$ we conclude that $b\in P.$
Since $b\in B$ was arbitrary, we conclude that $B\subseteq P.$ So, $P$ is a
prime ideal.$\blacksquare $
\end{Beweis}

\begin{rem}
Every completely prime ideal is prime over any (not necessarily
commutative)\ demiring. Example \ref{prime-not-cp} below provides a prime
ideal over a non-commutative \emph{ring} which is not completely prime.
\end{rem}

\begin{ex}
\label{prime-not-cp}Let $\mathbb{F}$ be any filed and $R:=M_{2}(\mathbb{F})$
be the ring of $2\times 2$ matrices over $\mathbb{F}.$ The zero-ideal $\{%
\mathbf{0}\}$ is a prime:\ if $I,J$ are non-zero ideals of $M_{2}(\mathbb{F}%
) $ with $IJ\subseteq \{\mathbf{0}\},$ then $R=R\cdot R=IJ=\{\mathbf{0}\},$
a contradiction. However, $\{\mathbf{0}\}$ is \emph{not} completely prime
since
\begin{equation*}
\left[
\begin{array}{cc}
0 & 1 \\
0 & 0%
\end{array}%
\right] \left[
\begin{array}{cc}
1 & 0 \\
0 & 0%
\end{array}%
\right] =\left[
\begin{array}{cc}
0 & 0 \\
0 & 0%
\end{array}%
\right] .\blacksquare
\end{equation*}
\end{ex}

\begin{defn}
We say that a demiring $(S,+,\cdot )$ has

\textbf{local units} iff for every \emph{nonempty} finite subset $%
\varnothing \neq F\subseteq S$ there exists $e:=e_{F}\in S$ such that%
\begin{equation*}
e^{2}=e,\qquad ex=xe=x\quad \text{for all }x\in F.
\end{equation*}
\end{defn}

\begin{defn}
Let $(S,+,\cdot )$ be a demiring.

\begin{enumerate}
\item We call a \emph{proper} ideal $\mathfrak{m}\varsubsetneqq S$

\textbf{maximal} iff $\mathfrak{m}$ is a maximal element in $\mathfrak{I}%
(S)\backslash \{S\}$, i.e. if $\mathfrak{m}\subseteq K\subseteq S$ for some $%
K\in \mathfrak{I}(S),$ then $\mathfrak{m}=K$ or $K=S$);

$k$\textbf{-maximal} iff $\mathfrak{m}$ is a maximal element in $\mathfrak{K}%
(S)\backslash \{S\},$ i.e. $\mathfrak{m}$ is \emph{subtractive} and if $%
\mathfrak{m}\subseteq K\subseteq S$ for some $K\in \mathfrak{K}(S)$ then $%
\mathfrak{m}=K$ or $K=S$).
\end{enumerate}
\end{defn}

\begin{defn}
We call a demiring $(S,+,\cdot )$ \textbf{local} ($k$\textbf{-local}) iff $S$
has a \emph{proper} (subtractive) ideal $\mathfrak{m}$ that contains every
\emph{proper} (subtractive)\ ideal of $S.$
\end{defn}

\begin{thm}
\label{lu-max-prime}Let $(S,+,\cdot )$ be a demiring with local units.

\begin{enumerate}
\item If $M$ is a maximal proper ideal, then $M$ is prime.

\item If $P$ be a $k$-maximal ideal of $S,$ then $P$ is prime.
\end{enumerate}
\end{thm}

\begin{Beweis}
Let $(S,+,\cdot )$ be a demiring with local units.

\begin{enumerate}
\item Let $I,J$ be ideals of $S$ such that $IJ\subseteq M.$ Suppose that $%
I\nsubseteqq M$ and choose $a\in I\backslash M.$ Since $S$ has local units,
there exists $e\in S$ such that $e^{2}=e$ and $ea=a=ae.$ In particular, $%
\{a=eae\}\cup Sa\cup aS\subseteq SaS$ and the ideal generated by $a$ is%
\begin{equation*}
<a>=\{\sum_{i=1}^{n}s_{i}at_{i}\mid n\geq 1,s_{i},t_{i}\in S\text{ for all }%
i\}.
\end{equation*}%
Notice that%
\begin{equation*}
M+<a>=(M\cup <a>)\cup (M+_{\text{set}}<a>),
\end{equation*}%
and so $M\varsubsetneqq M+<a>\subseteq S$ (since $a\notin M$). Since $M$ is
maximal, we have $M+<a>=S.$ Now let $b\in J$ be arbitrary, and choose $f\in
S $ such that $f^{2}=f$ and $fb=b=bf.$

Since $f\in M+<a>,$ we have three possibilities:

\begin{itemize}
\item $f=m\in M.$ In this case, $b=fb\in M.$

\item $f=\sum_{i=1}^{n}s_{i}at_{i}\in <a>.$ In this case, $%
fb=\sum_{i=1}^{n}(s_{i}at_{i})b=\sum_{i=1}^{n}(s_{i}a)(t_{i}b)\in
IJ\subseteq M.$

\item $f=m+\sum_{i=1}^{n}s_{i}at_{i}\in M+_{\text{set}}<a>$ (for some $\quad
m\in M$ and $s_{i},t_{i}\in S$). Multiplying on the right by $b$, we obtain%
\begin{equation*}
b=fb=mb+\sum_{i=1}^{n}(s_{i}at_{i})b=mb+\sum_{i=1}^{n}(s_{i}a)(t_{i}b)\in
M+_{\text{set}}IJ\subseteq M.
\end{equation*}%
Since $b\in J$ was arbitrary, we conclude that $J\subseteq M.$ So, $M$ is a
prime ideal.
\end{itemize}

\item Let $P$ be a $k$-maximal ideal of $S$. Let $x,y\in S$ be such that $%
xSy\subseteq P.$ Suppose $x\notin P.$ Since $S$ has local units, there
exists an idempotent $e\in S$ such that%
\begin{equation*}
e^{2}=e,\qquad ex=xe=x,\qquad ey=ye=y.
\end{equation*}

Set $C=P+<x>.$ Since $ex=x=xe,$ we have $x=exe\in SxS$ and so%
\begin{equation*}
<x>=\left\{ \sum_{i=1}^{n}s_{i}xt_{i}\text{ }\mid \text{ }n\geq 1,\text{ }%
s_{i},t_{i}\in S\right\}
\end{equation*}%
and
\begin{equation*}
C:=\left\{ \sum_{z\in F}z\ |\ \varnothing \neq F\underset{\text{finite}}{%
\subseteq }P\cup <x>\text{ }\right\} .
\end{equation*}

Clearly, $C=P+<x>$ is an ideal of $S$, and $P\varsubsetneqq C$ (since $%
x=exe\in C\backslash P$). Consequently, $P=\overline{P}\subsetneqq
C\subseteq \overline{C}\subseteq S.$ Since $P$ is $k$-maximal, it follows
that $\overline{C}=S.$ In particular, $e\in \overline{C}$ and so there exist
$c,d\in C$ such that $e+c=d.$

\textbf{Claim:} $Cy\subseteq P.$ Let $z\in C$ and write%
\begin{equation*}
z=z_{1}+\cdots +z_{n},\quad n\geq 1,\quad z_{i}\in P\cup SxS\text{ for every
}i.
\end{equation*}%
If $z_{i}\in P$, then $z_{i}y\in P$ (since $P$ is a right ideal). Otherwise,
we can write $z_{i}\in SxS$ and so%
\begin{eqnarray*}
z_{i} &=&\sum_{j=1}^{m_{i}}s_{ij}xt_{ij}\text{ for some }s_{ij},t_{ij}\in S.
\\
z_{i}y
&=&\sum_{j=1}^{m_{i}}(s_{ij}xt_{ij})y=\sum_{j=1}^{m_{i}}s_{ij}(xt_{ij}y)\in
P,
\end{eqnarray*}%
Therefore, $zy=\sum_{i=1}^{n}z_{i}y\in P.$ This proves the claim.

Now, since $e+c=d$, multiplying on the right by $y$ gives
\begin{equation*}
y+cy=ey+cy=dy,
\end{equation*}%
with $cy,dy\in Cy\subseteq P$ (by the claim). So, $y\in \overline{P}=P.$

Therefore, $P$ satisfied (\ref{aSb}) whence $P$ is a prime ideal by Lemma~%
\ref{prime-equiv}.$\blacksquare $
\end{enumerate}
\end{Beweis}

The first part of the following result generalizes \cite[Corollary 7.13]%
{Gol1999} (and \cite[Theorem 3.1]{SA1993}) from (commutative) semirings\ to
arbitrary \emph{unital} demirings. See also related resutls in \cite{Han2015}%
.

\begin{cor}
\label{max-prime}Let $(S;+;\cdot ,1)$ be a \emph{unital} demiring.

\begin{enumerate}
\item Every maximal ideal of $S$ is prime.

\item Every $k$-maximal ideal of $S$ is $k$-prime.
\end{enumerate}
\end{cor}

The following example shows that the assumption that the demiring $S$ has
local units in Theorem \ref{lu-max-prime} cannot be dropped.

\begin{ex}
\label{no-lu}Let $p$ be a prime number and let $S=(\mathbb{Z}/p\mathbb{Z}%
,+,\cdot _{0})$, where $x\cdot _{0}y=\bar{0}$ for all $x,y\in S.$ Then $S$
is a commutative hemiring with \emph{unique} maximal ideal $M=\{\bar{0}\}$
but $M$ is not prime.

To see this, notice that since $S$ has zero-multiplication, the ideals of $S$
are precisely the additive submonoids of the finite torsion group $\mathbb{Z}%
/p\mathbb{Z}$, hence is a subgroup. Since $p$ is prime, the only subgroups
are $\{\bar{0}\}$ and $S$. Thus $M=\{\bar{0}\}$ is the \emph{unique} maximal
ideal and is also the unique $k$-maximal ideal. However, $S$ itself is a
nonzero ideal and%
\begin{equation*}
S^{2}=\{xy:x,y\in S\}=\{\bar{0}\}\subseteq M,
\end{equation*}%
while $S\nsubseteqq M.$ This contradicts the defining ideal-product test for
$M$ to be prime (in fact, $M$ is not even semiprime).

\textbf{Claim:}\ $S$ has no local units. Pick any $x\neq \bar{0}.$ For every
$e\in S$ we have $ex=\bar{0}\neq x,$ so \emph{no} element of $S$ can act as
a local unit on $\{x\}.$ Thus $S$ has \emph{no} local units.$\blacksquare $
\end{ex}

\begin{lem}
\label{prod-closures}Let $(S,+,\cdot )$ be a demiring and $A,B$ be two-sided
(resp. left, right) ideals of $S.$

\begin{enumerate}
\item If $AB\subseteq P$ and $P\subseteq S$ is subtractive and closed under
addition, then $\overline{A}$ $\overline{B}\subseteq P.$

\item $\overline{A}$ $\overline{B}\subseteq \overline{AB}.$

\item $\overline{\overline{A}\text{ }\overline{B}}=\overline{AB}.$
\end{enumerate}
\end{lem}

\begin{Beweis}
Notice first that for any two-sided (resp. left, right) ideals of $S,$ the
subset $IJ\subseteq S$ is a two-sided (resp. left, right)\ ideal. We prove
the result for the left-ideals. The proof of the other versions is similar.
So, let $A,B$ be left-ideals.

\begin{enumerate}
\item Let $P\subseteq S$ be a subtractive and closed under addition. Assume
that $A,B$ are left\ ideals of $S$ with $AB\subseteq P.$

Let $x\in \overline{A}$ and $y\in \overline{B},$ so that%
\begin{equation*}
x+u=v,\qquad y+q=r\quad \text{for some }u,v\in A,\quad q,r\in B.
\end{equation*}%
Notice that $uq,vq,ur,vr\in AB\subseteq P.$ Moreover, we have $xq+uq=vq,$ $%
uy+uq=ur$ whence $xq,uy\in P.$ Notice that%
\begin{equation*}
xy+(xq+uy+uq)=(x+u)(y+q)=vr\in AB\subseteq P,
\end{equation*}%
whence $xy\in P.$ Since every product of an element of $\overline{A}$ with
an element of $\overline{B}$ belongs to $P,$ and $P$ is additively closed,
it follows that every nonempty finite sum of such products belongs to $P,$
i.e. $\overline{A}$ $\overline{B}\subseteq P.$

\item Apply (1) to $P:=\overline{AB}.$

\item We have $\overline{AB}\subseteq \overline{\overline{A}\text{ }%
\overline{B}}\subseteq \overline{\overline{AB}}=\overline{AB},$ whence $%
\overline{\overline{A}\text{ }\overline{B}}=\overline{AB}.\blacksquare $
\end{enumerate}
\end{Beweis}

The following result extends \cite[Proposition 3.5]{JRT2022} from
commutative semirings to arbitrary demirings.

\begin{thm}
\label{k-prime-prime}Let $S$ be a demiring. A \emph{subtractive} ideal $P$
if prime if and only if $P$ is $k$-prime.
\end{thm}

\begin{Beweis}
$(\Longrightarrow )$ This direction is trivial.

$(\Longleftarrow )$ Let $I,J$ be arbitrary ideals of $S$ with $IJ\subseteq
P. $ It follows, by Lemma \ref{prod-closures}, that $\overline{I}\overline{J}%
\subseteq P.$ By assumption, we have $\overline{I}\subseteq P$ whence $%
I\subseteq P,$ or $\overline{J}\subseteq P$ whence $J\subseteq
P.\blacksquare $
\end{Beweis}

\bigskip

\subsection*{Semiprime ideals}

\bigskip

We revisit the notions of semiprime ideals and $k$-semiprime ideals of a
(not necessarily unital) demiring. We prove that the semiprimality property $%
\mathbf{SP}$ of being a \emph{semiprime} ideal follows the exchange
principle, i.e. $\mathrm{SP}_{k}(S)=\mathfrak{K}(S)\cap \mathrm{SP}(S),$
where $\mathrm{SP}_{k}(S)$ is the class of $k$-semiprime subtractive ideals
and $\mathrm{SP}(S)$ is the class of all semiprime ideals of $S.$

\bigskip

\begin{definition}
Let $(S,+,\cdot )$ be a demiring. We call a \emph{proper} ideal $%
Q\varsubsetneqq S:$

\textbf{semiprime} iff whenever $I^{2}\subseteq Q$ for some ideal $I$ of $S,$
it follows that $I\subseteq Q;$

$k$-\textbf{semiprime} iff $Q$ is \emph{subtractive} and whenever $%
I^{2}\subseteq Q$ for some \emph{subtractive} ideal $I$ of $S,$ it follows
that $I\subseteq Q;$

\textbf{completely semiprime} iff $Q=\mathrm{Rad}(Q),$ where%
\begin{equation*}
\mathrm{Rad}(Q)=\{s\in S\mid s^{n}\text{ }\in Q\text{ for some }n\in \mathbb{%
N}\}.
\end{equation*}
\end{definition}

The following example illustrates the fact that a semiprime ideal of a
noncommutative semiring is not necessarily completely semiprime.

\begin{ex}
\label{npt-csp}Consider the semiring $\mathbb{W}_{+}^{\times }=(\mathbb{W}%
;+,0;\times ,1)$ of whole numbers with the usual addition and
multiplication, and the semiring $M_{2}(\mathbb{W}_{+}^{\times })$ of $%
2\times 2$ matrices over $\mathbb{W}_{+}^{\times }.$ The zero-ideal $\{%
\mathbf{0}\}$ is semiprime but \emph{not} completely semiprime. Suppose
there exists $I\neq \{\mathbf{0}\},$ a non-zero ideal of $M_{2}(\mathbb{W}%
_{+}^{\times }),$ such that $I^{2}=\{\mathbf{0}\}.$ Then there exists matrix
$A=(a_{i,j})\in I$ with $a_{i,j}>0$ for some $i,j\in \{1,2\}.$ Let $%
E_{11},E_{12},E_{21},E_{22}$ be the standard matrix unit. Since $I$ is an
ideal, we have
\begin{equation*}
a_{ij}E_{11}=E_{1i}AE_{j1}\in I,\qquad
(a_{ij}E_{11})^{2}=a_{ij}^{2}E_{11}\neq \mathbf{0},
\end{equation*}%
a contradiction to $I^{2}=\{\mathbf{0}\}.$ So, $I=\{\mathbf{0}\}.$ It
follows that $\{\mathbf{0}\}$ is a semiprime ideal. On the other hand, we
have%
\begin{equation*}
A:=\left[
\begin{array}{cc}
0 & 1 \\
0 & 0%
\end{array}%
\right] ,\qquad A^{2}=\left[
\begin{array}{cc}
0 & 0 \\
0 & 0%
\end{array}%
\right] ,
\end{equation*}%
i.e. $A^{2}\in \{\mathbf{0}\}$ but $A\notin \{\mathbf{0}\}.$ So, $\{\mathbf{0%
}\}$ is \emph{not} completely semiprime.$\blacksquare $
\end{ex}

\begin{theorem}
\label{sem-exchange}Let $S$ be a demiring. If $P$ is a $k$-semiprime ideal
of $S,$ then $P$ is semiprime.
\end{theorem}

\begin{Beweis}
Let $P$ be a $k$-semiprime ideal. Let $I$ be an arbitrary ideal with $%
I^{2}\subseteq P.$ Then it follows by Lemma~\ref{prod-closures} (2) that%
\begin{equation*}
\overline{I}^{2}\subseteq \overline{I^{2}}\subseteq \overline{P}=P.
\end{equation*}%
Since $\overline{I}$ is a $k$-ideal and $P$ is $k$-semiprime, it follows
that $\overline{I}\subseteq P$ and hence $I\subseteq P.\blacksquare $
\end{Beweis}

\section{Failure of the Exchange Principle}

\bigskip

\subsection*{Finite Generation}

\bigskip

\begin{definition}
We call a demiring $(S,+,\cdot )$

\textbf{bi-Noetherian} (resp. left Noetherian, right Noetherian) iff $S$
satisfies the ACC on its two-sided (resp. left, right) ideals;

$k$\textbf{-bi-Noetherian} (resp. left $k$-Noetherian, right $k$-Noetherian)
iff $S$ satisfies the ACC on its subtractive two-sided (resp. left, right)
ideals.

\textbf{Noetherian} ($k$\textbf{-Noetherian}) iff $S$ is left Noetherian and
right Noetherian (left $k$-Noetherian and right $k$-Noetherian).
\end{definition}

\begin{defn}
Let $(S,+,\cdot )\ $be a demiring. We say that a \emph{subtractive}
two-sided (resp. left, right) ideal $I$ is $k$\textbf{-finitely generated}
iff $I=\overline{J}$ for some finitely generated two-sided (resp. left,
right)$\ $ideal $J\subseteq S.$
\end{defn}

\begin{prop}
\label{Noeth-equiv}Let $(S,+,\cdot )$ be a demiring.

\begin{enumerate}
\item The following are equivalent:

\begin{enumerate}
\item $S$ is bi-Noetherian;

\item Every ideal of $S$ is finitely generated;

\item Any non-empty collection of ideals of $S$ has a maximal element.
\end{enumerate}

\item The following are equivalent:

\begin{enumerate}
\item $S$ is $k$-bi-Noetherian;

\item Every $k$-ideal of $S$ is $k$-finitely generated;

\item Any non-empty collection of $k$-ideals of $S$ has a maximal element.
\end{enumerate}
\end{enumerate}
\end{prop}

\begin{Beweis}
The proofs of $a\Longleftrightarrow b\Longleftrightarrow c$ in (1)\ and $%
(a\Longleftrightarrow c)$ in (2) are standard (and similar to the proofs of
the corresponding result of (not necessarily unital)\ rings. So, we prove
only $(a\Longleftrightarrow b)$ in (2) (cf. \cite[Remark 2.6]{Les2015}).

$(2a\Longrightarrow 2b)$ Assume that the demiring $S$ satisfies the ACC on
its \emph{subtractive} ideals. Let $K\in \mathfrak{K}(S).$ Suppose that $K$
were \emph{not} $k$-finitely generated. Choose $a_{1}\in K$ and consider the
subtractive ideals $K_{1}:=\overline{\langle a_{1}\rangle }\varsubsetneqq K$
(since $K$ is not $k$-finitely generated). Having chosen $a_{1},\cdots
,a_{n} $ and $K_{n}:=\overline{\langle a_{1},\ldots ,a_{n}\rangle }%
\varsubsetneqq K$ (since $K$ is not $k$-finitely generated), choose $%
a_{n+1}\in K\backslash K_{n}$ and set $K_{n+1}:=\overline{\langle
a_{1},\ldots ,a_{n},a_{n+1}\rangle }.$ Notice that $K_{n}\varsubsetneqq
K_{n+1}\varsubsetneqq K.$ This way, we construct an infinite strictly
ascending chain of subtractive ideals
\begin{equation*}
K_{1}\varsubsetneqq K_{2}\varsubsetneqq \cdots \varsubsetneqq
K_{n}\subsetneqq K_{n+1}\varsubsetneqq \cdots ,
\end{equation*}%
a contradiction to the assumption that $S$ is $k$-bi-Noetherian.

$(2b\Longrightarrow 2a)$ Assume that every subtractive ideal of $S$ is $k$%
\emph{-finitely generated}. Suppose that $K_{1}\subseteq K_{2}\subseteq
K_{3}\subseteq \cdots $ were an ascending chain of \emph{subtractive} ideals
of $S.$ By Lemma \ref{chain-union}, $K:=\bigcup\limits_{n\geq 1}K_{n}$ is a
\emph{subtractive} ideal of $S,$ whence $k$-finitely generated. Let $%
a_{1},\cdots ,a_{m}\in K$ such that $K=\overline{\langle a_{1},\ldots
,a_{m}\rangle }$ and choose $N$ such that $a_{1},\cdots ,a_{m}\in K_{N}$.
Since $K_{N}$ is subtractive and contains these generators, it follows by
Lemma \ref{closure-ideal} that%
\begin{equation*}
K=\overline{\langle a_{1},\ldots ,a_{m}\rangle }\subseteq \overline{K_{N}}%
=K_{N}\subseteq K.
\end{equation*}%
Hence $K=K_{N},$ i.e. the chain stabilizes. So, $S$ is $k$-bi-Noetherian.$%
\blacksquare $
\end{Beweis}

The following example shows that the class $\mathfrak{K}^{\text{f.g.}}(S)$
of $k$-finitely generated ideals does \emph{not} follow the exchange
principle, as there is a semiring $S$ with $\mathfrak{K}(S)\cap \mathfrak{I}%
^{\text{f.g.}}(S)\varsubsetneqq \mathfrak{K}^{\text{f.g.}}(S).$

\begin{ex}
\label{3failures}Consider the real interval $L=[0,1]\subset \mathbb{R}$ as a
join-semilattice with join $\vee _{L}=\max .$ Let $t:=1,$ adjoin $1^{\sharp
}\notin L$ and set $L^{\sharp }:=L\sqcup \{1^{\sharp }\}.$ Since the new top
$1^{\sharp }$ of $L^{\sharp }$ is join-irreducible, it follows by
Proposition \ref{modular-sem} that $S_{\vee }(L^{\sharp })=(L^{\sharp };\max
,0;\cdot _{\vee },1^{\sharp })$ is a commutative additively idempotent
semiring.

\begin{itemize}
\item $S_{\vee }(L^{\sharp })$ is local and $k$-local. In fact, the unique
maximal ideal $\mathfrak{m}=L$ is subtractive: if $x+a=\widetilde{a}$ with $%
a,\widetilde{a}\in \mathfrak{m}$, then $x$ cannot be $1^{\sharp }$ since $%
1^{\sharp }+a=1^{\sharp }\notin \mathfrak{m}$; consequently, $x\in L=%
\mathfrak{m}$.

\item $\mathfrak{m}$ is $k$-finitely generated. In fact, $\mathfrak{m}=%
\overline{<t>}=\overline{\{0,t\}}$.

\item $\mathfrak{m}$ is \emph{not} finitely generated.

Let $F=\{a_{1},\cdots ,a_{n}\}\subseteq \mathfrak{m}$ be any finite subset.
One can check easily that $\langle F\rangle =\{0\}\cup F.$ In particular,
every finitely generated ordinary ideal contained in $\mathfrak{m}$ is
finite. Since $\mathfrak{m}=[0,1]$ is infinite, the maximal ideal $\mathfrak{%
m}$ cannot be finitely generated.$\blacksquare $
\end{itemize}
\end{ex}

\begin{rem}
\label{lescot}An example of a commutative $k$-Noetherian (termed \emph{%
weakly Noetherian}) semiring whose maximal ideal is $k$-finitely generated
but not finitely generated already been given by Lescot \cite[Remark 2.6]%
{Les2015} to clarify the confusion the led to some wrong claims in \cite%
{AA2008}. His semiring is in fact induced by the bounded join-semilattice%
\begin{equation*}
T=\{0,y\}\cup \{x_{n}\mid n\in \mathbb{N}\},\quad 0<x_{n}<y,\quad
x_{n}\parallel x_{m}\text{ }(\text{for all }n\neq m),
\end{equation*}%
i.e. $S_{\vee }(T^{\sharp })=(T^{\sharp };\vee ,0;\cdot _{\vee },1^{\sharp
}),$ where $T^{\sharp }:=T\sqcup \{1^{\sharp }\}.$ The semiring $S_{\vee
}(T^{\sharp })$ is local and $k$-local and its unique maximal ideal $%
\mathfrak{m}=T=\overline{<y>}=\overline{\{0,y\}}$ is subtractive and $k$%
-finitely generated but \emph{not} finitely generated.$\blacksquare $
\end{rem}

\subsection*{Coatomicity}

\bigskip

\begin{defn}
We say that a demiring $(S,+,\cdot )$ is

\textbf{coatomic} ($k$\textbf{-coatomic}) iff every (subtractive) \emph{%
proper} ideal of $S$ is contained in some maximal ($k$-maximal) ideal,
equivalently the join-semilattice $(\mathfrak{I}(S),+)$ ($(\mathfrak{K}%
(S),\vee _{k})$)\ is coatomic;

\textbf{max-subtractive} iff every maximal ideal of $S$ is subtractive, i.e.
$\mathrm{Max}(S)\subseteq \mathfrak{K}(S);$

\textbf{maximality-transferring} iff every $k$-maximal ideal is maximal.
\end{defn}

\begin{lem}
\label{k-local}A demiring $(S,+,\cdot )$ is local ($k$-local) if and only if
$S$ is coatomic ($k$-coatomic) and has a \emph{unique} maximal ($k$-maximal)
ideal.
\end{lem}

The following example shows that a demiring with a unique maximal ($k$%
-maximal) ideal is not necessarily local ($k$-local).

\begin{ex}
\label{corrected-local}Let $p$ be a prime and $C=\mathbb{Z}/p\mathbb{Z}.$
Consider the \emph{nonunital} commutative hemiring $S=\mathbb{Q}/\mathbb{Z}%
\oplus \mathbb{Z}/p\mathbb{Z}$ with componentwise addition and with \emph{%
zero multiplication}; that is, $xy=0$ for all $x,y\in S.$ In particular,
multiplication imposes no additional restriction on its ideals: an ideal of $%
S$ is precisely an \emph{additive submonoid }of $S$ containing $0$.

We will show that $S$ has a \emph{unique} maximal ideal, but has a proper
ideal which is \emph{not} contained in that maximal ideal. Moreover, every
ideal of $S$ is subtractive. Consequently, the same assertions hold for the
maximal $k$-ideals and the $k$-locality condition.

\textbf{Claim I:}\ $S$ is subtractive. The additive group of $S$ is a
torsion abelian group, since both $\mathbb{Q}/\mathbb{Z}$ and $\mathbb{Z}/p%
\mathbb{Z}$ are \emph{torsion} groups. Let $J$ be an ideal of $S$, and let $%
x\in J$. There is a positive integer $n$ such that $nx=0$. Since $J$ is an
additive submonoid, $-x=(n-1)x\in J.$ It follows that $J$ is an additive
subgroup of $S$. Hence every ideal of $S$ is subtractive, and therefore $%
\mathfrak{I}(S)=\mathfrak{K}(S).$

\textbf{Claim II:}\ $S$ has a \emph{unique} maximal ($k$-maximal)\ ideal.
Consider the ideal $M=\mathbb{Q}/\mathbb{Z}\oplus \{\bar{0}\}.$ Notice that $%
M$ is a maximal ideal because $S/M\cong C=\mathbb{Z}/p\mathbb{Z}$ is a
simple abelian group. Conversely, let $N$ be an arbitrary maximal ideal of $%
S $. As shown above, $N$ is an additive subgroup. Thus $S/N$ is a nonzero
simple abelian group, and there is a prime $q$ such that $S/N\cong \mathbb{Z}%
/q\mathbb{Z}.$ Let $f:S\longrightarrow \mathbb{Z}/q\mathbb{Z}$ be the
canonical quotient homomorphism, followed by such an isomorphism. The group $%
D:=\mathbb{Q}/\mathbb{Z}$ is \emph{divisible}. Therefore its image under $f$
is a divisible subgroup of $\mathbb{Z}/q\mathbb{Z}$. The latter group has no
nonzero divisible subgroup, so $f(\mathbb{Q}/\mathbb{Z}\oplus \{\bar{0}%
\})=0. $ Since $f$ is surjective, its restriction to $\{0_{D}\}\oplus C$ is
also surjective. Hence there is a surjection $\mathbb{Z}/p\mathbb{Z}%
\longrightarrow \mathbb{Z}/q\mathbb{Z}.$ As $p$ and $q$ are prime, this
forces $q=p$, and the restriction is an isomorphism. It follows that $\ker
f=D\oplus \{\bar{0}\}=M.$ Thus $N=M,$ proving that $\mathrm{Max}(S)=\{M\}.$
Since every ideal is subtractive, the maximal $k$-ideals are the same, i.e. $%
\mathrm{\mathrm{\mathrm{Max}}}_{k}(S)=\{M\}=\mathrm{Max}(S).$

\textbf{Claim III:}\ $S$ is \emph{not} local (not $k$-local). Consider the
subtractive non-zero proper ideal $I=\{0_{D}\}\oplus \mathbb{Z}/p\mathbb{Z}%
\varsubsetneqq S.$ Notice that $(0_{D},\bar{1})\in I\backslash M,$ i.e. $%
I\nsubseteqq M.$ Since $M$ is the \emph{unique} maximal ideal, $I$ is \emph{%
not} contained in any maximal ideal of $S$. So, $S$ is not coatomic (not $k$%
-coatomic). It follows that $S$ is not local (not $k$-local).$\blacksquare $
\end{ex}

\begin{rems}
\label{compare-max}Let $(S,+,\cdot )$ be a demiring.

\begin{enumerate}
\item Every subtractive maximal ideal of $S$ is $k$-maximal.

\item If $S$ is max-subtractive and coatomic, then $S$ is $k$-coatomic.

\item Let $S$ be bi-subtractive. Then $S$ is coatomic if and only if $S$ is $%
k$-coatomic.
\end{enumerate}
\end{rems}

\begin{lem}
\label{chain-union}Let $(S,+,\cdot )$ be a demiring and $\mathcal{C}$ is a
nonempty chain of nonempty subsets of $S.$ If $\mathcal{C}\subseteq
\mathfrak{I}(S)$ ($\mathcal{C}\subseteq \mathfrak{K}(S)$), then $U_{\mathcal{%
C}}:=\bigcup\limits_{I\in \mathcal{C}}I$ is a (subtractive) ideal of $S$ and
is an upper bound of $\mathcal{C}$.
\end{lem}

\begin{lem}
\label{closure-ideal}Let $(S,+,\cdot )$ be a demiring. For any two-sided
(resp. left, right) ideal $A\subseteq S,$ the subtractive closure $\overline{%
A}$ of $A$ is the smallest subtractive two-sided (resp. left, right) ideal
of $S$ that contains $A.$
\end{lem}

\begin{thm}
\label{main-coat}Let $(S,+,\cdot )$ be a demiring.

\begin{enumerate}
\item If $S$ is unital, then $S$ is coatomic (and $k$-coatomic).

\item If $S$ is finitely generated ($k$-finitely generated)\ as a
(subtractive) ideal of itself, then $S$ is coatomic ($k$-coatomic).

\item If $S$ is bi-Noetherian ($k$-bi-Noetherian), then $S$ is coatomic ($k$%
-coatomic).

\item If $S$ is finite, then $S$ is coatomic (and $k$-coatomic).
\end{enumerate}
\end{thm}

\begin{Beweis}
\begin{enumerate}
\item Let $I$ be a (subtractive)\ \emph{proper} ideal of $S$ and consider
\begin{equation}
\mathcal{F}_{I}=\{J\in \mathfrak{I}(S)\text{ }\mid \text{ }I\subseteq
J\subsetneqq S\}\quad \text{(}\mathcal{F}_{I}^{k}=J\in \mathfrak{K}(S)\text{
}\mid \text{ }I\subseteq J\subsetneqq S\}\text{)}  \label{FI}
\end{equation}%
ordered by inclusion. Since $I\in \mathcal{F}_{I}$ ($I\in \mathcal{F}%
_{I}^{k} $), this set is nonempty. Let $\mathcal{C}$ be any nonempty chain
in $\mathcal{F}_{I}$ ($\mathcal{F}_{I}^{k}$) By Lemma \ref{chain-union}, $U_{%
\mathcal{C}}:=\bigcup\limits_{J\in \mathcal{C}}J$ is a (subtractive) ideal
and is an upper bound of $\mathcal{C}$. It also contains $I$. Notice that $%
U_{\mathcal{C}}\varsubsetneqq S:$ Otherwise $1\in U_{\mathcal{C}}$ and so
there exists $J_{0}\in \mathcal{C}$ such that $1\in J_{0}$ whence $J_{0}=S$,
contradicting to $J_{0}\in \mathcal{F}_{I}$ ($J_{0}\in \mathcal{F}_{I}^{k}$).

Thus every \emph{nonempty} chain in $\mathcal{F}_{I}$ ($\mathcal{F}_{I}^{k}$%
) has an upper bound in $\mathcal{F}_{I}$ ($\mathcal{F}_{I}^{k}$). The empty
chain has the upper bound $I$. By Zorn's lemma, $\mathcal{F}_{I}$ ($\mathcal{%
F}_{I}^{k}$)\ has a maximal element $M$. If $M\subseteq J\varsubsetneqq S$
for some (subtractive)\ ideal $J$, then $J\in \mathcal{F}_{I}$ ($\mathcal{F}%
_{I}^{k}$), and the maximality of $M$ in $\mathcal{F}_{I}$ ($\mathcal{F}%
_{I}^{k}$) gives $J=M$. Therefore $M$ is a maximal ($k$-maximal) ideal
containing $I.$

\item Let $I$ be a (subtractive)\ proper ideal and consider $\mathcal{F}_{I}$
($\mathcal{F}_{I}^{k}$) as defined in (\ref{FI}). Since $I\in \mathcal{F}%
_{I} $ ($I\in \mathcal{F}_{I}^{k}$), this set is nonempty. Let $\mathcal{C}$
be a nonempty chain in $\mathcal{F}_{I}$ ($\mathcal{F}_{I}^{k}$)\ and
consider the (subtractive)\ two-sided (resp. left, right) ideal $U_{\mathcal{%
C}}=\bigcup\limits_{J\in \mathcal{C}}J$ (cf. Lemma \ref{chain-union}).

Suppose $U_{\mathcal{C}}=S.$ Since $S$ is finitely generated ($k$-finitely
generated), $S=<a_{1},\cdots ,a_{n}>$ ($S=\overline{<a_{1},\cdots ,a_{n}>}$)
for some finite subset $\{a_{1},\cdots ,a_{n}\}\subseteq S=U_{\mathcal{C}}.$
Pick $J_{i}\in \mathcal{C}$ with $a_{i}\in J_{i},$ for $i=1,\cdots ,n.$
Since $\mathcal{C}$ is a chain and $n<\infty ,$ there exists $J_{0}\in
\mathcal{C}$ such that $a_{1},\cdots ,a_{n}\in J_{0}.$ It follows that%
\begin{equation*}
S=\langle a_{1},\ldots ,a_{n}\rangle \subseteq J_{0}\text{ (}S=\overline{%
<a_{1},\cdots ,a_{n}>}\subseteq \overline{J_{0}}=J_{0}\text{),}
\end{equation*}%
so $J_{0}=S$, a contradiction.

Thus $U\varsubsetneqq S,$ a proper (subtractive)\ ideal, and belongs to $%
\mathcal{F}_{I}$ ($\mathcal{F}_{I}^{k}$). By Zorn's Lemma, there is a
maximal ($k$-maximal) ideal containing $I.$

\item Obvious. This follows also by (2)\ as $S$ bi-Noetherian ($k$%
-bi-Noetherian)\ implies that $S$ is finitely generated ($k$-finitely
generated) as a (subtractive)\ ideal by Proposition \ref{Noeth-equiv}.

\item Follows by (3).$\blacksquare $
\end{enumerate}
\end{Beweis}

\bigskip

The following example shows that sufficient conditions of being unital or
bi-Noetherian ($k$-bi-Noetherian \ref{main-coat})\ in Theorem are \emph{not}
necessarily conditions for a demiring to be coatomic ($k$-coatomic).

\bigskip

\begin{ex}
\label{infinite-F2}Let $V=\bigoplus\limits_{n\geq 1}\mathbb{Z}_{2}e_{n}$ be
an infinite-dimensional vector space over $\mathbb{Z}_{2}$. Equip $V$ with
its usual addition and define multiplication by
\begin{equation*}
xy=0\text{ for all }x,y\in V.
\end{equation*}%
Then $S=(V;+,0;\cdot _{0})$ is a \emph{nonunital} commutative hemiring.

Since the multiplication imposes no additional restriction, the ideals of $S$
are precisely the \emph{nonempty} additive subsemigroups of $V$. Moreover,
we have%
\begin{equation*}
\mathfrak{I}(S)=\mathfrak{K}(S)=\{\text{vector subspaces of }V\}.
\end{equation*}%
Let $W$ be any proper ideal. The quotient vector space $V/W$ is \emph{nonzero%
}. Choose a nonzero linear functional $f:V/W\longrightarrow \mathbb{Z}_{2}.$
For completeness, such an $f$ can be obtained by choosing a basis of $V/W$,
assigning value $1$ to one basis vector and value $0$ to all other basis
vectors, and extending linearly. Then $\ker f$ is a maximal proper subspace
of $V/W$, since $(V/W)/\ker f\cong \mathbb{Z}_{2}$ is one-dimensional over
itself. Consider the quotient map%
\begin{equation*}
\pi :V\longrightarrow V/W,\text{ }v\longmapsto \lbrack v]
\end{equation*}%
The inverse image $M=\pi ^{-1}(\ker f),$ where is the quotient map, is a
maximal ideal of $S$ containing $W$. Since every ideal is subtractive, it is
also a $k$-maximal ideal. Thus $S$ is coatomic and $k$-coatomic.

Nevertheless, $S$ is \emph{neither} Noetherian \emph{nor} $k$-Noetherian.
Indeed, the ideals $V_{n}=\func{span}_{\mathbb{Z}}\{e_{1},\ldots ,e_{n}\}$
satisfy
\begin{equation*}
V_{1}\subsetneqq V_{2}\subsetneqq V_{3}\subsetneqq \cdots .
\end{equation*}%
Also, $S$ is \emph{not} finitely generated as an ideal: finitely many
vectors have support contained in a finite subset of $\mathbb{N}$, and their
additive span cannot be all of $V$.$\blacksquare $
\end{ex}

The following example illustrates that being bi-Artinian does \emph{not}
guarantee being coatomic ($k$-coatomic).

\begin{ex}
\label{ex:Pruefer}Fix a prime number $p$, and let $\mathbb{Z}_{p^{\infty }}$
be the \emph{Pr\"{u}fer }$p$\emph{-group}, written additively. Then $\mathbb{%
Z}_{p^{\infty }}=(\mathbb{Z}_{p^{\infty }},+,\cdot _{0})$ is a \emph{%
nonunital} commutative hemiring with%
\begin{equation*}
xy=0\qquad (\text{for all }x,y\in \mathbb{Z}_{p^{\infty }}).
\end{equation*}%
\textbf{Claim:} Every additive subsemigroup of $\mathbb{Z}_{p^{\infty }}$ is
a subgroup.

Let $A$ be an additive subsemigroup of $\mathbb{Z}_{p^{\infty }}$ and let $%
x\in A$. Since $x$ has finite order, say $p^{n}$, additive closure gives%
\begin{equation*}
0=p^{n}x\in A,\qquad -x=(p^{n}-1)x\in A.
\end{equation*}%
Thus $A$ is a subgroup. Since multiplication is zero, the ideals of $\mathbb{%
Z}_{p^{\infty }}$ are exactly the subgroups of $\mathbb{Z}_{p^{\infty }}$.
Every subgroup of the Pr\"{u}fer group is either $\mathbb{Z}_{p^{\infty }}$
or one of its unique finite cyclic subgroups $\mathbb{Z}_{p^{n}}$, where $%
n\geq 0$ and $\mathbb{Z}_{p^{0}}=\{0\}$. In particular,%
\begin{equation*}
\mathfrak{I}(S)=\mathfrak{K}(S)=\{\{0\},\mathbb{Z}_{p},\mathbb{Z}_{p^{2}},%
\mathbb{Z}_{p^{3}},\ldots ,\mathbb{Z}_{p^{\infty }}\}.
\end{equation*}%
No proper ideal is maximal, because for every $n\geq 0$,
\begin{equation*}
\mathbb{Z}_{p^{n}}\subsetneqq \mathbb{Z}_{p^{n+1}}\subsetneqq \mathbb{Z}%
_{p^{\infty }}.
\end{equation*}%
Consequently, $\mathbb{Z}_{p^{\infty }}$ is \emph{neither} coatomic \emph{nor%
} $k$-coatomic.

On the other hand, $\mathbb{Z}_{p^{\infty }}$ is an Artinian hemiring. Any
descending chain that ever leaves $\mathbb{Z}_{p^{\infty }}$ is a descending
chain among $\mathbb{Z}_{p^{0}},\mathbb{Z}_{p^{1}},\mathbb{Z}_{p^{2}},\cdots
.$ The corresponding exponents form a nonincreasing sequence of nonnegative
integers, which must stabilize. Thus $S$ is Artinian with respect to its
two-sided ideal lattice, but it has \emph{no} maximal ideals.$\blacksquare $
\end{ex}

\subsection*{Maximality}

\bigskip

It was claimed in \cite[Proposition 3.2]{GD2024} that every $k$-maximal
ideal of a semiring is maximal, i.e. that \emph{maximality} follows the
exchange principal. We provide several counterexamples showing this is
\textbf{not true }in general. Moreover, we provide sufficient conditions on
the (maximal) ideals of $S$ that fix the defect.

\bigskip

The failure of the exchange principle for maximality can occur in different
degrees. We first provide a finite commutative semiring in which a $k$%
-maximal ideal fails to be maximal, even though the semiring is both local
and $k$-local. We then consider the semiring of $\mathbb{W}_{+}^{\times }$
of whole numbers with its usual operations, where the failure is much
stronger: \emph{none} of its $k$-maximal ideals is a maximal ideal. In
particular, the latter example shows that maximality transfer can fail
simultaneously for every $k$-maximal ideal of a semiring.

\bigskip

\begin{ex}
\label{B(3,2)}Consider the semiring $B(3,2)=(\{0,1,2\};\oplus ,0;\otimes ,1)$
where%
\begin{equation*}
\begin{tabular}{ccccc}
\begin{tabular}{cccc}
$\oplus $ & $0$ & $1$ & $2$ \\
$0$ & $0$ & $1$ & $2$ \\
$1$ & $1$ & $2$ & $2$ \\
$2$ & $2$ & $2$ & $2$%
\end{tabular}
&  &  &  &
\begin{tabular}{cccc}
$\otimes $ & $0$ & $1$ & $2$ \\
$0$ & $0$ & $0$ & $0$ \\
$1$ & $0$ & $1$ & $2$ \\
$2$ & $0$ & $2$ & $2$%
\end{tabular}%
\end{tabular}%
\end{equation*}%
One can check easily that%
\begin{equation*}
\mathfrak{I}(B(3,2))=\{\{0\},\text{ }\{0,2\},\text{ }\{0,1,2\}\},\text{ }%
\mathfrak{K}(B(3,2))=\{\{0\},\text{ }\{0,1,2\}\}.
\end{equation*}%
Notice that $K:=\{0,2\}\ $is \emph{not} subtractive as $\overline{K}=B(3,2):$
$1+2=2\in K,$ so $1\in \overline{K}$ but $1\notin K.$ So, $\mathfrak{k}%
=\{0\} $ is a $k$-maximal ideal, but \emph{not} maximal as $\mathfrak{k}%
\varsubsetneqq \{0,2\}\varsubsetneqq B(3,2).$

Notice that $B(3,2)$ is coatomic and $k$-coatomic (in fact local and $k$%
-local). Every \emph{proper} ideal of $B(3,2)\ $is contained in the unique
maximal ideal $\mathfrak{m}=\{0,2\},$ and every subtractive \emph{proper}
ideal is contained in the unique $k$-maximal ideal $\mathfrak{k}%
=\{0\}.\blacksquare $
\end{ex}

\bigskip

In fact, it was already observed by Sen and Adhikari \cite{SA1993} that a $k$%
-maximal ideal is \emph{not necessarily} maximal. In fact, the example below
is extreme in the sense that \textbf{no} $k$-maximal ideal of the semiring
is maximal! We provide details of the counterexample they gave and fix what
appears to be a typo (namely missing the $\{0\}$ in the ideal $%
B_{p}:=\{0\}\cup \{n\in \mathbb{N}$ $\mid $ $n\geq p\}$) in the proof of
Claim III below.

\bigskip

\begin{ex}
\label{kmax-not-max}\emph{(\cite[Remark 4.2]{SA1993})} Consider the semiring
$\mathbb{W}_{+}^{\times }:=(\mathbb{W};+,0;\times ,1)$ of \emph{whole numbers%
} with the usual addition and multiplication. None of the $k$-maximal ideals
of $\mathbb{W}_{+}^{\times }$ is maximal. The $k$-ideals of $\mathbb{W}%
_{+}^{\times }$ are the principal ideal $(n),$ whence the $k$-maximal ideals
of $\mathbb{W}_{+}^{\times }$ are the principal ideals $(p),$ where $p$ is a
prime \cite[Proposition 4.1]{SA1993}.

\textbf{Claim I:}\ If $J\subseteq \mathbb{W}$ is a subtractive ideal and $%
a,b\in J,$ then $\gcd (a,b)\in J.$ If $b=0,$ define $\gcd (a,0)=a$ if $a\neq
0;$ otherwise $\gcd (0,0)=0.$ Then $\gcd (a,0)\in J$ for all $a.$ Suppose $%
a\geq b>0$ and write $a=qb+r$ for some $q,r\in \mathbb{W}$ and $0\leq r<b.$
Then $r\in \overline{J}=J$ (since $J$ is subtractive). Repeating this
argument through the Euclidean algorithm shows that every successive
remainder belongs to $\overline{J}=J.$ The last nonzero remainder is indeed $%
\gcd (a,b),$ whence $\gcd (a,b)\in \overline{J}=J.$

\textbf{Claim II:}\ $\mathfrak{m}:=p\mathbb{W}$ is a $k$-maximal ideal.

It's obvious that $\mathfrak{m}$ is a subtractive ideal. Let $K$ be a \emph{%
proper} $k$-ideal with $\mathfrak{m}\subseteq K\varsubsetneqq \mathbb{W}.$
Let $n\in K$ and write $n=mp+r$ with $0\leq r<p.$ Then $n-r\in \mathfrak{m}%
\subseteq K$ and $r+(n-r)=n\in K$ whence $r\in \overline{K}=K$ (since $K$ is
subtractive). If $r=0,$ then $n=mp\in \mathfrak{m}$. Suppose $0<r<p.$ Since $%
p$ is prime, we conclude that $1=\gcd (p,r)\in K,$ whence $K=\mathbb{W}$ (a
contradiction).

\textbf{Claim III:}\ $\mathfrak{m}:=p\mathbb{W}$ is \emph{not} a maximal
ideal.

Consider the ideal%
\begin{equation*}
B:=\{0\}\cup \{n\in \mathbb{N}\mid n\geq p\}.
\end{equation*}%
Then $\mathfrak{m}\varsubsetneqq B\varsubsetneqq \mathbb{W}$ ($p+1\in
B\backslash \mathfrak{m}$ and $1\in \mathbb{W}\backslash B$) with $\overline{%
B}=\mathbb{W}$. So, the $k$-maximal ideal $\mathfrak{m}$ is \emph{not}
maximal among all ideals of $\mathbb{W}_{+}^{\times }.\blacksquare $
\end{ex}

\begin{rem}
\label{gap-GD2024}The gap in the proof of \cite[Proposition~3.2,
pp.~3108--3109]{GD2024} was the \emph{false assumption} that the subtractive
closure of a \emph{proper} ideal of $S$ is also proper. However, in general:
$K\varsubsetneqq S\nRightarrow \overline{K}\varsubsetneqq S$. For instance,
in Example \ref{kmax-not-max}: we have $B\varsubsetneqq \mathbb{W}$ but $%
\overline{B}=\mathbb{W}$.
\end{rem}

The gap in \cite[Proposition~3.2, pp.~3108--3109]{GD2024} clarified in
Remark \ref{gap-GD2024} suggests introducing a class of demirings with no
such gap.

\begin{defn}
We say that a demiring $(S,+,\cdot )$ is $k$\textbf{-bounded} iff $\overline{%
I}\neq S$ for any \emph{proper} ideal $I\varsubsetneqq S.$
\end{defn}

\begin{lem}
\label{k-bounded}Let $(S,+,\cdot )$ be a demiring.

\begin{enumerate}
\item If $S$ is $k$-bounded, then $S$ is max-subtractive.

\item Let $S$ be coatomic. Then $S$ is $k$-bounded if and only if $S$ is
max-subtractive.
\end{enumerate}
\end{lem}

\begin{Beweis}
Let $(S,+,\cdot )$ be a demiring.

\begin{enumerate}
\item Assume that $S$ is $k$-bounded. Let $\mathfrak{m}$ be a maximal ideal
of $S.$ Since $\mathfrak{m}\varsubsetneqq S$ (a proper ideal by the
definition of maximal ideals), we have $\mathfrak{m}\subseteq \overline{%
\mathfrak{m}}\varsubsetneqq S.$ Since $\mathfrak{m}$ is maximal, it follows
that $\mathfrak{m}=\overline{\mathfrak{m}},$ i.e. $\mathfrak{m}$ is
subtractive.

\item Let $S$ be coatomic. Assume that $S$ is max-subtractive.

Let $I$ be a proper ideal of $S.$ Since $S$ is coatomic, there exists a
maximal ideal $\mathfrak{m}$ such that $I\subseteq \mathfrak{m}%
\varsubsetneqq S.$ Since $S$ is max-subtractive, $\mathfrak{m}=\overline{%
\mathfrak{m}},$ whence $\overline{I}\subseteq \overline{m}=m\varsubsetneqq
S. $ So, $S$ is $k$-bounded.$\blacksquare $
\end{enumerate}
\end{Beweis}

\begin{ex}
\label{SjL-k-bounded}Let $(L,\vee ,0)$ be a bounded join-semilattice, adjoin
$1^{\sharp }\notin L,$ set $L^{\sharp }:=L\sqcup \{1^{\sharp }\}$ and
declare $x<1^{\sharp }$ for all $x\in L.$ The commutative additively
idempotent semiring $S_{\vee }(L^{\sharp })$ (cf. Proposition \ref%
{modular-sem}) is local, $k$-bounded and its \emph{unique} maximal ideal $%
\mathfrak{m}=L,$ and this ideal is subtractive (since $1^{\sharp }$ is
join-irreducible).$\blacksquare $
\end{ex}

The following result fixes \cite[Proposition~3.2, pp.~3108--3109]{GD2024}:

\begin{prop}
\label{closure-not-S}Each of the conditions below is \emph{sufficient} for a
demiring $(S,+,\cdot )\ $to be maximality-transferring:

\begin{enumerate}
\item $S$ is $k$-bounded; \emph{or}

\item $S$ is coatomic and max-subtractive.
\end{enumerate}
\end{prop}

\begin{Beweis}
Let $\mathfrak{q}$ be a $k$-maximal ideal, \emph{i.e.} a maximal element in $%
\mathfrak{K}(S)\backslash \{S\}.$

\begin{enumerate}
\item Assume that $S$ is $k$-bounded.

Suppose $\mathfrak{q}$ were \emph{not} maximal in $\mathfrak{I}(S)\backslash
\{S\}$ and let $J\varsubsetneqq S$ be such that $\mathfrak{q}\varsubsetneqq
J.$ Since $S$ is $k$-bounded, we have $\overline{\mathfrak{q}}=\mathfrak{q}%
\varsubsetneqq J\subseteq \overline{J}\varsubsetneqq S,$ whence $\mathfrak{q}%
\varsubsetneqq \overline{J}$ (a contradiction since $\mathfrak{q}$ is
maximal in $\mathfrak{K}(S)\backslash \{S\}$). So, $\mathfrak{q}$ is maximal
in $\mathfrak{I}(S)\backslash \{S\}.$

\item This follows from Lemma \ref{k-bounded} and (1).$\blacksquare $
\end{enumerate}
\end{Beweis}

\bigskip

\section{Strong Irreducibility}

\bigskip

\begin{defn}
Let $(S,+,\cdot )$ be a demiring.

\begin{enumerate}
\item We call a \emph{proper} ideal $P\varsubsetneqq S$

\textbf{irreducible} iff whenever $I\cap J=P$ for any $I,J\in \mathfrak{I}%
(S),$ it follows that $I=P$ or $J=P;$

\textbf{strongly irreducible} iff whenever $I\cap J\subseteq P$ for any $%
I,J\in \mathfrak{I}(S),$ it follows that $I\subseteq P$ or $J\subseteq P.$

\item We call a \emph{proper} subtractive ideal $P\varsubsetneqq S$

$k$-\textbf{irreducible} iff whenever $I\cap J=P$ for any $I,J\in \mathfrak{K%
}(S),$ it follows that $I=P$ or $J=P;$

\textbf{strongly }$k$-\textbf{irreducible} iff whenever $I\cap J\subseteq P$
for any $I,J\in \mathfrak{K}(S),$ it follows that $I\subseteq P$ or $%
J\subseteq P.$
\end{enumerate}
\end{defn}

\bigskip

\begin{lem}
\label{prime-strongly}Let $(S,+,\cdot )$ be a demiring.

\begin{enumerate}
\item Every prime ideal is strongly irreducible.

\item Every $k$-prime ideal is strongly $k$-irreducible.
\end{enumerate}
\end{lem}

\begin{Beweis}
Let $P$ be a prime ($k$-prime) ideal of $S.$ Let $A,B$ be (subtractive)
ideals of $S$ such that $A\cap B\subseteq P.$ Notice that $AB\subseteq A\cap
B\subseteq P,$ whence $A\subseteq P$ or $B\subseteq P.$ It follows that $P$
is strongly irreducible (strongly $k$-irreducible).$\blacksquare $
\end{Beweis}

\bigskip

It was claimed in \cite[Proposition~3.16]{GD2024} that being "$k$\emph{%
-irreducible}" and being "\emph{strongly }$k$\emph{-irreducible}"\emph{\ }%
follow the exchange principle. The following example shows \textbf{neither}
of these two properties do!

\begin{ex}
\label{ex:N5}Consider the pentagon $N_{5}=\{0,a,b,c,t\}$ with%
\begin{equation*}
0<a<c<t,\qquad 0<b<t,\qquad a,c\parallel b.
\end{equation*}%
Adjoint $1^{\sharp }$ to $N_{5}$ and set $N_{5}^{\sharp }:=N_{5}\sqcup
\{1^{\sharp }\}$ so that the top $1^{\sharp }\neq 0$ is join-irreducible. By
Proposition \ref{modular-sem} (1), $S_{\vee }(N_{5}^{\sharp
}):=(N_{5}^{\sharp };\vee ,0;\cdot _{\vee },1^{\sharp })$ is a commutative
additively idempotent local semiring with unique maximal ideal $\mathfrak{m}%
:=N_{5}$ and $\mathfrak{K}(S_{\vee }(N_{5}^{\sharp }))\cong \func{Idl}%
(N_{5}^{^{\sharp }})$ as lattices.

\begin{itemize}
\item \textbf{All ideals.} Direct calculations, or applying \ref{modular-sem}
(2), give us%
\begin{eqnarray*}
\mathfrak{I}(S_{\vee }(N_{5}^{\sharp })) &=&\{N_{5}^{\sharp }\}\cup
\{I\subseteq N_{5}\text{ }\mid \text{ }0\in I\text{ and }I\text{ is closed
under }\vee \} \\
&=&\{\{0,a,b,c,t,1^{\sharp }\},\{0\},\ \{0,a\},\ \{0,b\},\
\{0,c\},\{0,t\},\{0,a,c\},\{0,a,t\}, \\
&&\{0,b,t\},\{0,c,t\},\{0,a,b,t\},\{0,a,c,t\},\ \{0,b,c,t\},\
\{0,a,b,c,t\}\}.
\end{eqnarray*}

\item \textbf{Failure of Modularity for }$\mathfrak{K}(S).$\textbf{\ }Set%
\begin{equation*}
A=\{0,a\},\quad B=\{0,b\},\quad C=\{0,a,c\},\quad T=N_{5},\quad
S=N_{5}^{\sharp }.
\end{equation*}%
Direct calculations, or applying \ref{modular-sem} (4), give us\textbf{\ }%
\begin{eqnarray*}
\mathfrak{K}(S_{\vee }(N_{5}^{\sharp })) &=&\{D\subseteq N_{5}^{\sharp }%
\text{ }\mid \text{ }0\in D,\text{ }D\text{ is a down-set closed under }\vee
\} \\
&=&\{\{0\},\ \{0,a\},\ \{0,b\},\ \{0,a,c\},\ N_{5},\ N_{5}^{\sharp }\}.
\end{eqnarray*}%
Notice that
\begin{equation*}
\{0\}<A<C<T<\ S,\quad 0<B<T<\ S,\quad A,C\parallel B,
\end{equation*}%
whence $\mathfrak{K}(S_{\vee }(N_{5}^{\sharp }))\cong N_{5}^{\sharp }$ is
non-modular by Lemma \ref{mod-dist}.

\item \textbf{Failure of strong irreducibility.} The subtractive ideal $%
C=\{0,a,c\}$ is strongly $k$-irreducible but \emph{not} strongly irreducible.

The only $k$-ideals \emph{not} contained in $C$ are $B,T,S.$ Notice that%
\begin{equation*}
B\cap T=B=B\cap S,\quad T=T\cap S,
\end{equation*}%
whence $C$ is strongly $k$-irreducible. On the other hand, setting $%
D:=\{0,t\}$ we have%
\begin{equation*}
B\cap D=\{0\}\subseteq C,\qquad B\nsubseteqq C,\qquad D\nsubseteqq C,
\end{equation*}%
i.e. $C$ is \emph{not} strongly irreducible.

\item \textbf{Failure of irreducibility. }The subtractive ideal $A=\{0,a\}$
is $k$-irreducible but \emph{not} irreducible.

The $k$-ideals containing $A$ are exactly $A,C,T,S$, and they form a chain.
Let $I,J\in \{A,C,T,S\}$ be such that $A=I\cap J$, and say $I$ is the
smaller of $\{I,J\}.$ Then $A=I.$ So, $A$ is $k$-irreducible.

On the other hand, However, the ordinary ideals $I=\{0,a,c\}$ and $%
J=\{0,a,b,t\}$ satisfy%
\begin{equation*}
I\cap J=\{0,a\}=A,\qquad A\varsubsetneqq I,\quad A\varsubsetneqq J,
\end{equation*}%
i.e. $A$ is \emph{not} irreducible.

\item \textbf{Failure of preserving finite intersections by the subtractive
closure.} It follows directly from the definition of the subtractive closure
that%
\begin{equation*}
\overline{B}\cap \overline{D}=B\cap T=B\neq \{0\}=\overline{\{0\}}=\overline{%
B\cap D}.
\end{equation*}

\item \textbf{The proper-closure property.} Despite all the failures above,
the semiring $S_{\vee }(N_{5}^{\sharp })$ is $k$-bounded. Let $I$ be a
proper ideal. Then $I\subseteq T,$ whence $\overline{I}\subseteq \overline{T}%
=T\neq S.$ Although $S_{\vee }(N_{5}^{\sharp })$ is not subtractive, every
maximal ideal is subtractive, i.e. $S_{\vee }(N_{5}^{\sharp })$ is
max-subtractive.$\blacksquare $
\end{itemize}
\end{ex}

\bigskip

Lemma~2.1(7) of \cite{GD2024} stated that the subtractive closure of ideals
of a commutative semiring commutes with \emph{arbitrary} intersections. This
is not true even for \emph{binary} intersections as shown in \cite{Abu2026}
(and \cite{SGBS}). Consequently, the proof of Proposition~3.16 of \cite%
{GD2024}, which invokes Lemma~2.1(7) of the same paper, is invalid. In fact,
the claim in its stated generality is \textbf{false} as we have seen in
Example \ref{ex:N5}.

\bigskip

To fix the statement and the proof of \cite[Proposition 3.16]{GD2024} we
need the following class of demirings.

\begin{defn}
We say that a demiring $(S,+,\cdot )\ $is \textbf{bi-nucleus} (resp. \textbf{%
left nucleus}, \textbf{right nucleus})\ iff $\overline{I\cap J}=\overline{I}%
\cap \overline{J}$ for any pair $\{I,J\}$ of two-sided (resp. left, right)
ideals of $S.$ We call $S$ a \textbf{nucleus demiring }iff $S$ is left
nucleus and right nucleus.
\end{defn}

\bigskip

The following result fixes \cite[Proposition~3.16]{GD2024} and extends it to
arbitrary (not necessarily commutative) bi-nucleus demirings.

\bigskip

\begin{prop}
Let $(S,+,\cdot )$ be a \emph{bi-nucleus} demiring.

\begin{enumerate}
\item A \emph{proper} ideal $P$ of $S$ is strongly $k$-irreducible if and
only if $P$ is subtractive and strongly irreducible.

\item A \emph{proper} ideal $P$ of $S$ is $k$-irreducible if and only if $P$
is subtractive and irreducible.
\end{enumerate}
\end{prop}

\begin{Beweis}
Assume that the demiring $S$ is bi-nucleus.

\begin{enumerate}
\item $(\Longrightarrow )$ Let $P\varsubsetneqq S$ be a \emph{proper} ideal
and assume that $P$ is strongly $k$-irreducible. Then $P$ is subtractive (by
definition). Suppose that $I\cap J\subseteq P$ for some ideals $I,J$ of $S.$
Since $S$ is bi-nucleus, we have%
\begin{equation*}
\overline{I}\cap \overline{J}=\overline{I\cap J}\subseteq \overline{P}=P.
\end{equation*}%
Since $P$ is strongly $k$-irreducible, we conclude that $\overline{I}%
\subseteq P$ whence $I\subseteq P,$ or $\overline{J}\subseteq P$ whence $%
J\subseteq P.$ So, $P$ is strongly irreducible.

$(\Longleftarrow )$ Trivial.

\item $(\Longrightarrow )$ Let $P\varsubsetneqq S$ be a \emph{proper} ideal
and assume that $P$ is $k$-irreducible. Then $P$ is subtractive (by
definition). Suppose that $P=I\cap J$ for some ideals $I,J$ of $S.$ Since $S$
is bi-nucleus, we have%
\begin{equation*}
\overline{I}\cap \overline{J}=\overline{I\cap J}=\overline{P}=P.
\end{equation*}%
Since $P$ is $k$-irreducible, we conclude that $\overline{I}=P\subseteq
I\subseteq \overline{I}$ and so $P=I,$ or $\overline{J}=P\subseteq
J\subseteq \overline{J}$ whence $P=J.$ So, $P$ is irreducible.

$(\Longleftarrow )$ Trivial.$\blacksquare $
\end{enumerate}
\end{Beweis}

\begin{ex}
\label{C4}Let $S=\{0,1,b,t\}$ be the four-element chain
\begin{equation*}
C_{4}:0<1<b<t.
\end{equation*}%
Then $S=(C_{4},\max ,\odot )$ is a commutative additively idempotent
semiring whose addition and multiplication tables are%
\begin{equation*}
\begin{array}{c|cccc}
\max & 0 & 1 & b & t \\ \hline
0 & 0 & 1 & b & t \\
1 & 1 & 1 & b & t \\
b & b & b & b & t \\
t & t & t & t & t%
\end{array}%
\qquad
\begin{array}{c|cccc}
\odot & 0 & 1 & b & t \\ \hline
0 & 0 & 0 & 0 & 0 \\
1 & 0 & 1 & b & t \\
b & 0 & b & t & t \\
t & 0 & t & t & t%
\end{array}%
\end{equation*}%
with $0_{S}=0$ and $1_{S}=1.$ Notice that $S$ is a commutative additively
idempotent semiring.

Set $J:=\{0,t\}$ and $K=\{0,b,t\}.$ One can easily see that%
\begin{equation*}
\mathfrak{I}(S)=\{\{0\},J,K,S\},\qquad \{0\}<J<K<S,\qquad
\end{equation*}%
On the other hand, we have $\mathfrak{K}(S)=\{\{0\},S\}$ since%
\begin{equation*}
\max \{b,t\}=t\in J\text{ but }b\notin J,\qquad \max \{1,b\}=b\in K\text{
but }1\notin K.
\end{equation*}%
Since that ideals of $S$ form a chain: the semiring $S$ is nucleus. It is
obvious that the only proper subtractive ideal, namely $\{0\}$ is strongly
irreducible.

On the other hand, $\{0\}$ is a maximal element in $\mathfrak{K}%
(S)\backslash \{S\}$ but \emph{not} maximal in $\mathfrak{I}(S)\backslash
\{S\},$ i.e. $\{0\}$ is a $k$-maximal ideal but \emph{not} a maximal ideal,
and so it provides an additional counterexample to \cite[Proposition 3.2]%
{GD2024}. Notice also that $S$ is an example of a local $k$-local semiring.$%
\blacksquare $
\end{ex}

While the statement of Proposition~3.22 in \cite{GD2024} is true, its proof
(which relies on the false claims of Propositions 3.2 and 3.16 of the same
paper) is invalid. We provide a corrected proof that bypasses both of these
propositions. So, the conclusion of \cite[Proposition~3.22]{GD2024}
therefore remains valid for commutative semirings \emph{with minimality
understood relative to the given }$k$\emph{-ideal}.

\bigskip

\begin{defn}
We say that a demiring $(S,+,\cdot )$ has the (\textbf{Subtractive})\
\textbf{Strongly Irreducible Covering Property}, which we abbreviate as
\textbf{SICP} ($k$\textbf{-SICP}), iff every \emph{proper} (subtractive)\
ideal $I$ is contained in a strongly irreducible (strongly $k$-irreducible)
ideal, respectively.
\end{defn}

\begin{lem}
\label{kmax-strong-irr}Let $(S,+,\cdot )$ be a demiring. If $S$ is coatomic (%
$k$-coatomic) and has local units, then $S$ has the SICP ($k$-SICP).
\end{lem}

\begin{Beweis}
Let $(S,+,\cdot )$ be a demiring and let $I$ be a \emph{proper}
(subtractive) ideal of $S.$ Since $S$ is coatomic ($k$-coatomic), $I$ is
contained is a maximal ($k$-maximal) ideal $M.$ Since $S$ has local units, $%
M $ is prime ($k$-prime)\ by Theorem \ref{lu-max-prime}, whence strongly
irreducible (strongly $k$-irreducible) by Lemma \ref{prime-strongly}.$%
\blacksquare $
\end{Beweis}

The following result fixes the proof of \cite[Proposition 3.22]{GD2024} and
extends it to a wider class of demirings.

\begin{thm}
\label{main-SI}Let $(S,+,\cdot )$ be a demiring with the SICP ($k$-SICP),
respectively. Then every proper (subtractive) ideal $I$ of $S$ is contained
in an ideal that is \emph{minimal} among the strongly irreducible (strongly $%
k$-irreducible) ideals containing $I$.
\end{thm}

\begin{Beweis}
Let $I$ be a proper (subtractive) ideal of $S$, and consider the collection
\begin{equation*}
\mathcal{E}(I)=\left\{ J\ |\ I\subseteq J,\ J\text{ is a strongly
irreducible (strongly $k$-irreducible) ideal of }S\right\} .
\end{equation*}%
Since $S$ has the SICP ($k$-SICP), the collection $\mathcal{E}$ is \emph{%
nonempty}. Order $\mathcal{E}$ by reverse inclusion.

\textbf{Claim:}\ Every chain in $(\mathcal{E},\preceq )$ has an upper bound
in $\mathcal{E}$.

Let $\mathcal{C}$ be a nonempty chain in $(\mathcal{E},\preceq )$ and
consider the (subtractive)\ ideal $Q=\bigcap\limits_{J\in \mathcal{C}}J.$
Notice that $I\subseteq Q$ whence $Q\neq \varnothing ,$ and $Q\subseteq
J\varsubsetneqq S$ for every $J\in \mathcal{C}$ whence $Q\varsubsetneqq S.$

\textbf{Claim: }We now prove that $Q$ is strongly irreducible (strongly $k$%
-irreducible).

Let $A,B$ be arbitrary (subtractive)\ ideals of $S$ such that $A\cap
B\subseteq Q.$ Suppose that $A\nsubseteqq Q$ and pick $a\in A\backslash Q.$
By the definition of $Q,$ there exists $J_{0}\in \mathcal{C}$ such that $%
a\notin J_{0}.$ Since $A\cap B\subseteq Q\subseteq J_{0}$ and $J_{0}$ is
strongly irreducible (strongly $k$-irreducible), it follows that $B\subseteq
J_{0}.$ We claim that $B\subseteq J$ for every $J\in \mathcal{C}$. Indeed,
let $J\in \mathcal{C}$. Since $\mathcal{C}$ is a chain, either $J\subseteq
J_{0}$ or $J_{0}\subseteq J$. If $J\subseteq J_{0}$, then $a\notin J_{0}$
implies $a\notin J$. Since $A\cap B\subseteq Q\subseteq J,$ the strong
irreducibility (strong $k$-irreducibility) of $J$ yields $B\subseteq J.$ On
the other hand, if $J_{0}\subseteq J$, then $B\subseteq J_{0}\subseteq J$,
as desired. Consequently, $B\subseteq \bigcap_{J\in \mathcal{C}}J=Q.$ Thus $%
Q $ is strongly irreducible (strongly $k$-irreducible), i.e. $Q\in \mathcal{E%
}$.

Finally, for every $J\in \mathcal{C}$ we have $Q\subseteq J$, which means
that $J\preceq Q.$ Therefore $Q$ is an upper bound of $\mathcal{C}$ in $(%
\mathcal{E},\preceq )$.

Hence, Zorn's lemma applies, and so $(\mathcal{E},\preceq )$ has a \emph{%
maximal element} $P\in \mathcal{E}$. By the definition of the
reverse-inclusion order, $P$ is \emph{minimal} with respect to inclusion
among the strongly irreducible (strongly $k$-irreducible) ideals containing $%
I.\blacksquare $
\end{Beweis}

Combining Theorem \ref{main-SI} and Lemma \ref{kmax-strong-irr} gives:

\begin{cor}
Let $(S,+,\cdot )$ be a demiring. If $S$ is coatomic ($k$-coatomic) and has
local units, then every proper (subtractive) ideal $I$ of $S$ is contained
in an ideal that is \emph{minimal} among the strongly irreducible (strongly $%
k$-irreducible) ideals containing $I$.
\end{cor}

The following result, which follows directly from Theorem \ref{main-coat}
(1), Lemma \ref{kmax-strong-irr} and Theorem \ref{main-SI}, recovers \cite[%
Proposition 3.22]{GD2024} and generalizes to arbitrary unital semirings (not
necessarily with an absorbing $0$).

\begin{cor}
\label{main-unital}If $(S,+,\cdot )$ is a \emph{unital} demiring, then every
proper (subtractive) ideal $I$ of $S$ is contained in an ideal that is \emph{%
minimal} among the strongly irreducible (strongly $k$-irreducible) ideals
containing $I$.
\end{cor}

\bigskip

\textbf{Declarations}

\bigskip

\begin{itemize}
\item \textbf{Funding: }No funding was received to assist with the
preparation of this manuscript.

\item \textbf{Financial Interests: }The author has no relevant financial or
non-financial interests to disclose.

\item \textbf{Usage of AI: }The manuscript was audited by ChatGPT 6.2 Astra
and Claude Sonnet 5.5. The author is solely responsible for the correctness
of all results and examples/counterexamples in this manuscript.
\end{itemize}


\begin{thebibliography}{Abu2026-B}
\bibitem[AA2008]{AA2008} R. Ebrahimi Atani and S. Ebrahimi Atani, \emph{%
Ideal theory in commutative semirings}, Bul. Acad Stiin te Repub. Mold. Mat.
(2008), 14-23.

\bibitem[Abu2026]{Abu2026} J.~Abuhlail, \emph{Semirings Induced by
Semilattices}, https://arxiv.org/html/2611.32271v1.

\bibitem[Abu2026-B]{Abu2026-B} J.~Abuhlail, \emph{Semirings with Modular
Lattices of (Subtractive) Ideals}, https://arxiv.org/html/2612.04556v1.

\bibitem[FFJ2022]{FFJ2022} A. Facchini, C. A. Finocchiaro and G. Janelidze,
\emph{Abstractly constructed prime spectra}, Algebra Univers. 83, No. 1,
Paper No. 8, 38 p. (2022).

\bibitem[GD2024]{GD2024} A.~Goswami and T.~Dube, \emph{Some aspects of }$k$%
\emph{-ideals of semirings},\ Rendiconti del Circolo Matematico di Palermo,
Series 2 73 (2024), 3105--3117. \href{https://doi.org/10.1007/s12215-024-01097-1}%
{doi:10.1007/s12215-024-01097-1}.

\bibitem[Gol1999]{Gol1999} J.~S. Golan, Semirings and Their Applications,
\emph{Mathematics and Its Applications}, Kluwer Academic Publishers,
Dordrecht, 1999. See Chapter~6, \textquotedblleft Ideals in
Semirings,\textquotedblright\ pp.~65--83, \href{https://doi.org/10.1007/978-94-015-9333-5}%
{doi:10.1007/978-94-015-9333-5}.

\bibitem[GR1977]{GR1977} R. D. Griepentrog and H. J. Weinert, \emph{%
Embedding semirings by translational hulls}, Semigroup Forum 14 (1977),
235-246.

\bibitem[Gra2010]{Gra2010} G. Gr\"{a}tzer, \emph{Lattice Theory: Foundations}%
, Birkhauser (2010).

\bibitem[Han2015]{Han2015} S.-C. Han, \emph{Maximal }$k$\emph{-ideals and }$%
r $\emph{-ideals in semirings,}\ Journal of Algebra and Its Applications 14
(10) (2015), Article 1250195. \href{https://doi.org/10.1142/S0219498812501952}%
{doi:10.1142/S0219498812501952}.

\bibitem[Hen1958]{Hen1958} M. Henriksen, \emph{Ideals in Semirings with
Commutative Addition}, Notices of the American Mathematical Society, Vol. 6
(3), Issue 31, June 1958, p. 321.

\bibitem[JRT2022]{JRT2022} J. Jun, S. Ray and J. Tolliver, \emph{Lattices,
spectral spaces, and closure operations on idempotent semirings}, J. Algebra
594, 313-363 (2022).

\bibitem[Les2015]{Les2015} P. Lescot, \emph{Prime and primary ideals in
semirings}, Osaka J. Math. 52, No. 3, 721-736 (2015).

\bibitem[Van1934]{Van1934} H. S. Vandiver, \emph{Note on a simple type of
algebra in which the cancellation law of addition does not hold}, Bulletin
of the American Mathematical Society 40 (1934), 914--921.

\bibitem[SA1993]{SA1993} M. K. Sen and M. R. Adhikari, \emph{On maximal }$k$%
\emph{-ideals of semirings}, Proc. Am. Math. Soc. 118, No. 3, 699-703 (1993).

\bibitem[SGBS]{SGBS} P.~Sengupta, A.~Goswami, P.~Biswas, and S.~K. Sardar,
\emph{On the subtractive ideal structure of commutative semirings},\
arXiv:2601.02120 [math.RA], version~2, posted 1 September 2026. \href{https://arxiv.org/abs/2601.02120}%
{arXiv:2601.02120}.
\end{thebibliography}
\end{document}